\pdfoutput=1
\documentclass[11pt]{amsart}

\usepackage[T1]{fontenc}
\usepackage[utf8]{inputenc}
\usepackage{amsmath,amssymb,amsthm,mathtools}
\usepackage{tikz-cd}
\usepackage{xcolor}
\usepackage{hyperref}
\hypersetup{
  colorlinks = true,
  linkcolor  = blue!60!black,
  citecolor  = blue!60!black,
  urlcolor   = blue!60!black
}
\usepackage{cleveref}

\newcommand{\UU}{\mathcal{U}}
\newcommand{\VV}{\mathcal{V}}
\newcommand{\WW}{\mathcal{W}}

\newcommand{\Zero}{\mathbf{0}}
\newcommand{\One}{\mathbf{1}}
\newcommand{\Two}{\mathbf{2}}
\newcommand{\N}{\mathbb{N}}

\newcommand{\Lift}[1]{\mathrm{Lift}_{#1}}
\newcommand{\liftmap}{\mathrm{lift}}
\newcommand{\lowermap}{\mathrm{lower}}
\newcommand{\hSet}[1]{\mathrm{Set}_{#1}}
\newcommand{\W}{\mathrm{W}}
\newcommand{\ssup}{\mathrm{sup}}
\newcommand{\fib}[2]{#1^{-1}(#2)}

\definecolor{agdablue}{HTML}{5E8CB8}

\makeatletter
\let\ttt@plain\texttt
\renewcommand{\texttt}[1]{{\footnotesize\color{agdablue}\ttt@plain{#1}}}
\makeatother

\usepackage{aliascnt}
\newcommand{\sharedtheorem}[3]{%
  \newaliascnt{#1}{theorem}%
  \newtheorem{#1}[#1]{#2}%
  \aliascntresetthe{#1}%
  \crefname{#1}{#2}{#3}%
  \Crefname{#1}{#2}{#3}%
}

\theoremstyle{plain}
\newtheorem{theorem}{Theorem}[section]
\crefname{theorem}{Theorem}{Theorems}
\Crefname{theorem}{Theorem}{Theorems}

\crefname{section}{Section}{Sections}
\Crefname{section}{Section}{Sections}
\crefname{subsection}{Section}{Sections}
\Crefname{subsection}{Section}{Sections}
\sharedtheorem{proposition}{Proposition}{Propositions}
\sharedtheorem{lemma}{Lemma}{Lemmas}
\sharedtheorem{corollary}{Corollary}{Corollaries}

\theoremstyle{definition}
\sharedtheorem{definition}{Definition}{Definitions}
\sharedtheorem{examples}{Examples}{Examples}
\sharedtheorem{remark}{Remark}{Remarks}
\sharedtheorem{question}{Question}{Questions}

\title{There are more groups in the next universe}
\author[M.~Bezem]{Marc Bezem}
\address{Department of Informatics, University of Bergen, Norway}
\author[T.~Coquand]{Thierry Coquand}
\address{Department of Computer Science and Engineering, Chalmers
  University of Technology and University of Gothenburg, Sweden}
\author[P.~Dybjer]{Peter Dybjer}
\address{Department of Computer Science and Engineering, Chalmers
  University of Technology and University of Gothenburg, Sweden}
\author[M.~H.~Escard\'o]{Mart\'in H\"otzel Escard\'o}
\address{School of Computer Science, University of Birmingham, United
  Kingdom}
\date{\today}

\begin{document}

\begin{abstract}
  We show that, for every universe $\UU$ in a univalent type theory,
  there are more groups in the next universe $\UU^+$ than in~$\UU$, in
  the following sense. Every group in $\UU$ has an isomorphic copy
  in~$\UU^+$, and there is a group in $\UU^+$ that is isomorphic to no
  group in~$\UU$. We work in Martin-L\"of type theory with W-types and
  a hierarchy of universes, assuming univalence and the existence of
  propositional truncations, and we do not assume propositional
  resizing. The group is the free group on the type of ordinals, which
  is a set in $\UU^+$ with no copy in~$\UU$ by the Burali-Forti
  argument. The main technical contribution is that the fibers of the
  insertion of generators of this free group have copies in~$\UU$, so
  that a copy of the free group in $\UU$ would give a copy of the type
  of ordinals. We also prove the counterpart of this result for other
  algebraic structures, such as abelian groups, commutative rings and
  lattices, and we show that function and propositional extensionality
  suffice in place of univalence. We discuss the simplifications that
  arise if set quotients, propositional resizing or classical axioms are
  assumed.
\end{abstract}

\maketitle

\setcounter{tocdepth}{1}
\tableofcontents

\section{Introduction}

We show that, for every universe $\UU$, there are more groups in the
next universe $\UU^+$ than in~$\UU$, in the following sense. Every
group in $\UU$ has an isomorphic copy in~$\UU^+$, and we construct a
group in $\UU^+$ that is isomorphic to no group in~$\UU$
(\Cref{sec:more-groups}). We work in Martin-L\"of type theory with
W-types and a hierarchy of universes, assuming univalence and the
existence of propositional truncations, and we do not assume
propositional resizing. We also discuss the simplifications that
arise if set quotients, propositional resizing or classical axioms
are assumed. \Cref{sec:setting} presents the type theory and
recalls the notions of univalent mathematics that we use, such as
sets, propositions, propositional truncations and size.

Universes are types of types. They serve, for example, to define a
type family indexed by the natural numbers as a function $\N \to \UU$
by induction on~$\N$, and to define types of mathematical structures,
such as the type of groups in a universe, which is the subject of
this paper.

Given that a universe is a type, it is natural to ask whether a type
theory can have a universe $\UU$ with $\UU : \UU$. Martin-L\"of's
original type theory had such a universe~\cite{ML71}, and
Girard~\cite{Girard71} showed that this theory is inconsistent. Type
theories with hierarchies of universes avoid the
inconsistency~\cite{martinlof:predicative}, and the type theories
used in practice for univalent mathematics include such
hierarchies~\cite{hottbook,cubical:agda,agda:unimath}. A common
feature is that every universe $\UU$ has a successor universe $\UU^+$
with $\UU : \UU^+$.

The inconsistency of $\UU : \UU$ has a counterpart in these theories,
namely that the universe $\UU$, which is a type in~$\UU^+$, is not
equivalent to any type in~$\UU$. This holds in Martin-L\"of type
theory with W-types, without univalence or any other axiom, by an
adaptation of Coquand's paradox of trees~\cite{coquand:trees}
(\Cref{sec:more-types}). Since every type in $\UU$ has an equivalent
copy in~$\UU^+$, this says that there are more types in the next
universe.

Following the HoTT book~\cite{hottbook}, we take a group to be a set
equipped with group structure, where a set is a type whose identity
types are propositions. Under univalence, the universe $\UU$ is not a
set, and so the previous paragraph does not produce a set in $\UU^+$
with no copy in~$\UU$. Such sets are harder to find, and we know three
that are obtained using univalence. The ordinals in~$\UU$ form a set
in~$\UU^+$ with no copy in~$\UU$, by the Burali-Forti argument
(\Cref{sec:more-sets}), and it is locally $\UU$-small, meaning that its
identity types have copies in~$\UU$, a condition that our construction
of the free group uses. The type of iterative sets is a second
example~\cite{gylterud2018}, where the argument is Russell's rather than
Burali-Forti's, and, if images of $\UU$-small types in locally
$\UU$-small types are $\UU$-small (called replacement by
Rijke~\cite{Rijke2017,Rijke2025}), the set truncation of the universe is
a third, by a result of Christensen~\cite[Theorem 2.6]{christensen2024}.
Under propositional resizing, the type of functions from $\UU$ to the type
of propositions in~$\UU$ is a fourth (\Cref{prop:powerset-resizing}).
The first has a counterpart that is obtained without univalence. If we
assume function and propositional extensionality and propositional
truncations instead, the quotient of the type of ordinals by equivalence
of ordinals is such a set, and so the main theorem also holds under
these assumptions (\Cref{sec:without-univalence}). The type of all sets
in~$\UU$, which is not a set, also has no copy in~$\UU$, and so the types
of sets in $\UU$ and in $\UU^+$ are not equivalent
(\Cref{thm:sets-no-copy}).

The type of ordinals is moreover a monoid, with ordinal addition as the
monoid operation and the empty ordinal as neutral element. A monoid
structure transports along the lifting of types to the next universe,
and from this we derive that there are also more pointed types, more
magmas and more monoids in the next universe
(\Cref{sec:more-magmas-and-monoids}).

For groups this argument does not apply, because any group structure on
the type of ordinals gives excluded middle
(\Cref{sec:group-structure-on-ordinals}), which we do not assume. We
instead take the free group on a locally $\UU$-small set in~$\UU^+$ with
no copy in~$\UU$, and show that it is isomorphic to no group in~$\UU$.
Our formalization takes the free group on the type of ordinals, for
concreteness.

For this we need more than the universal property of the free group. We
use two further properties of the insertion of generators
$\eta : A \to F A$, namely that it is an embedding and that it is a
$\UU$-small map, meaning that its fibers have copies in~$\UU$. If a
$\UU$-small map has a codomain with a copy in~$\UU$, then its domain has
a copy in~$\UU$ as well, because the domain is equivalent to the sum of
the fibers, and so an isomorphic copy of the free group in $\UU$ would
give a copy of~$A$ in~$\UU$, which does not exist.

To establish the two properties, we construct the free group concretely,
as a quotient of the type of words over the generators and their
formal inverses, following Mines, Richman and Ruitenburg~\cite{mrr:1988}
(\Cref{sec:the-free-group}). Their construction does not require the
generators to have decidable equality, and it shows that the insertion
of generators is an embedding. The main technical contribution of this
paper is a proof that the insertion of generators is moreover
$\UU$-small when the type of generators is a locally $\UU$-small set
(\Cref{sec:size-of-insertion}). Under propositional resizing this would
be immediate, the fibers of an embedding being propositions, but we do
not assume resizing. Working without resizing, our main results hold in
cubical type theory~\cite{CohenEtAl2018}, which gives univalence a
computational interpretation, without propositional resizing added as an
axiom.

We also need to keep track of the universes where quotients live, and
with them free groups. With set quotients assumed, the free group on a
type in $\UU^+$ lives in~$\UU^+$. Our main results assume propositional
truncations instead of set quotients, and the quotient constructed from
truncations lives in~$\UU^{++}$. The technique that resizes the
insertion of generators also shows that this free group has a copy
in~$\UU^+$, so the construction reaches the same universe either way.
The constructions of quotients that we use are those
of~\cite{deJongEscardo2023}.

The main theorem has a counterpart in pure Martin-L\"of type theory with
W-types, without univalence or any other axiom
(\Cref{sec:more-egroups}). There setoids, types equipped with an
equivalence relation, take the place of sets, and groups over setoids,
with the group laws holding up
to the relation, take the place of groups. The universe itself, with
type equivalence as the relation, serves as the type of generators,
because the type of equivalences of two types in $\UU$ is in~$\UU$, with
no univalence involved, and the free group over a setoid is constructed
without quotients, the relation of the setoid replacing the quotient.
This gives a group over a setoid in~$\UU^+$ that is isomorphic to no
group over a setoid in~$\UU$ (\Cref{thm:more-egroups}).

Classical assumptions simplify the argument. By a classical theorem of
Hajnal and Kert\'esz~\cite{hajnal:kertesz}, the axiom of choice gives
that every inhabited set admits a group structure. Excluded middle gives
the free group by words in normal form, together with propositional
resizing, which makes the insertion of generators $\UU$-small because it
is an embedding.

The free-group construction is specific to groups. For the free
structures of other algebraic theories, such as abelian groups and
commutative rings, we describe a filtered-colimit presentation that
gives the same two properties of the insertion of generators, and we
derive from it that there are also more abelian groups and more
commutative rings in the next universe (\Cref{sec:free-structures}).
More generally, this holds for every algebraic theory whose operation
symbols and equations are indexed by types in~$\UU$ and that has a
structure with two distinct elements (\Cref{thm:more-structures}).

The results of Sections~\ref{sec:setting} to~\ref{sec:more-egroups} are
formalized in Agda~\cite{Agda} in the TypeTopology
repository~\cite{TypeTopology}. The formalization does not
cover~\Cref{sec:free-structures,sec:without-univalence}, whose results
are proved in the paper only. Martin-L\"of type theory is a fragment of
Agda, and TypeTopology works in this fragment, with the options
\texttt{-{}-safe} and \texttt{-{}-without-K}. Univalence, propositional
truncations and the other principles of \Cref{sec:assumptions} are
hypotheses of the results that use them, so that each result records the
principles it depends on. The main theorem on groups was announced in
2021~\cite{bcde:largegroup}. A companion Agda file~\cite{bcde:companion}
lists each numbered item of the paper together with what establishes it,
so that a reader can walk the two side by side.

\subsection*{Organization}

\Cref{sec:setting} presents the type theory in which we work and recalls
the notions of size and of set quotient that the paper uses.
\Cref{sec:more-types} proves, in Martin-L\"of type theory with
W-types and without axioms, that the universe $\UU$ has no copy
in~$\UU$, and derives that no universe embedding $\UU \to \UU^+$ has
a section.
\Cref{sec:more-sets} proves, using univalence, that the type of ordinals
in~$\UU$ is a locally $\UU$-small set in $\UU^+$ with no copy in~$\UU$,
by the Burali-Forti argument, and proves the same for two further sets,
the type of iterative sets and, if images of $\UU$-small types in
locally $\UU$-small types are $\UU$-small, the set truncation of the
universe. It also proves that the type of sets in~$\UU$ has no copy
in~$\UU$, and that the same holds, under propositional resizing, for the
set of functions from $\UU$ to the type of propositions in~$\UU$.
\Cref{sec:more-magmas-and-monoids} derives from the result on ordinals that
there are more pointed types, magmas and monoids in the next universe,
the type of ordinals being a monoid under addition.
\Cref{sec:group-structure-on-ordinals} proves that any group
structure on the type of ordinals gives excluded middle, and that the
same holds for the two further sets.
\Cref{sec:more-groups} constructs the free group on any type as a
quotient of a type of words, following Mines, Richman and
Ruitenburg~\cite{mrr:1988}, with set quotients that may raise the
universe. The insertion of generators is an embedding when the
generators form a set. If this set is in $\UU^+$ and is locally
$\UU$-small, the insertion is also $\UU$-small. From this we derive
the main theorem, that there is a group in $\UU^+$ that is not
isomorphic to any group in~$\UU$.
\Cref{sec:more-egroups} proves a counterpart of the main theorem in
Martin-L\"of type theory with W-types and no axioms, with setoids in
place of sets and the universe itself, under type equivalence, as
the type of generators.
\Cref{sec:free-structures} describes a filtered-colimit presentation of
the free structures of other algebraic theories, which gives the same
two properties of the insertion of generators for abelian groups and
commutative rings, and derives that there are more abelian groups
and more commutative rings in the next universe, and, more generally,
more structures of other algebraic theories.
\Cref{sec:discussion} discusses the effect of stronger assumptions,
other constructions of a group and other structures, proves the main
theorem without univalence, and ends with three questions about sets in
the next universe.

\section{Setting}
\label{sec:setting}

In this section, which can be consulted on demand, we present the type
theory in which we work and the assumptions that we draw on, and
recall the notions of size and of set quotient, and replacement.

\subsection{The type theory}

We work informally, but rigorously, in Martin-L\"of type theory with
the empty type~$\Zero$, the unit type~$\One$ with element~$\star$, the
type $\Two$ of booleans with elements $0$ and~$1$, the type $\N$ of
natural numbers, binary sums $X + Y$, product types
$\Pi_{x : X}\, A\,x$, sum types $\Sigma_{x : X}\, A\,x$, identity
types $x = y$, W-types
\[
  \W_{a : A}\, T\,a,
\]
whose elements are written $\ssup\,(a, \varphi)$ with $a : A$ and
$\varphi : T\,a \to \W_{a : A}\, T\,a$, and a hierarchy of universes,
for which we write $\UU$, $\VV$ and~$\WW$, closed under successor and
binary least upper bound. We write $\UU^+$ for the successor of~$\UU$,
so that $\UU$ is a type in~$\UU^+$, and $\UU \sqcup \VV$ for the least
upper bound of two universes. The universes are not cumulative, and so a
type in $\UU$ is not a type in~$\UU^+$. We write $X : \UU$, or say that
$X$ is a type in~$\UU$, for membership in a universe. Lists over a type
$X$ are defined from the above, and we write $[\,]$ for the empty list
and $x\,s$ for the list with head $x$ and tail~$s$.

We reason internally in this type theory. The negation $\neg X$ of a
type $X$ is the type $X \to \Zero$, and a statement that there is no
object of some kind, such as a copy of $\UU$ in~$\UU$, is the negation
of the type of such objects, which we prove in the theory.

For a type $X$ in $\UU$ and a universe~$\VV$, the type
\[
  \Lift{\VV} X \;:\equiv\; X \times \One_{\VV},
\]
with $\One_{\VV}$ the unit type of~$\VV$, is in $\UU \sqcup \VV$. We
write $\liftmap\, x = (x, \star)$ for $x : X$, and
$\lowermap : \Lift{\VV} X \to X$ for the first projection, so that
$\lowermap\, (\liftmap\, x) = x$.

A type $X$ is a \emph{proposition} if any two of its elements are
equal, and a \emph{set} if its identity types are propositions. The
propositions in~$\UU$ form a type $\Omega_{\UU}$ in~$\UU^+$. A map
$f : X \to Y$ is an \emph{embedding} if its fibers
\[
  \fib{f}{y} \;:\equiv\; \Sigma_{x : X}\, (f\,x = y)
\]
are propositions, and $f$ is \emph{left-cancellable} if $f\,x = f\,y$
implies $x = y$. A left-cancellable map into a set is an embedding. A
map is an \emph{equivalence} if it has a section and a retraction, and
we write $X \simeq Y$ for the type of equivalences from $X$
to~$Y$~\cite[Section~4.3]{hottbook}.

The \emph{set truncation} of a type $X$ in a universe~$\UU$ is a set
in~$\UU$ with a map from $X$ that is universal among the maps from $X$
into sets~\cite[Section~6.9]{hottbook}.

\subsection{Assumptions}
\label{sec:assumptions}

Different sections make different assumptions, and we state them at
the beginning of each section or with each result. They are drawn
from the following.
\begin{enumerate}
\item Univalence~\cite[Section~2.10]{hottbook}, which gives function
  extensionality and propositional extensionality. Some results assume
  these two alone.
\item Propositional truncations. The \emph{propositional truncation} of
  a type $X$ in a universe~$\UU$ is a proposition $\lVert X \rVert$
  in~$\UU$ with a map from $X$ that is universal among the maps from $X$
  into propositions~\cite[Section~3.7]{hottbook}. We write $\exists$ and
  $\vee$ for the truncations of $\Sigma$ and~$+$. A type is
  \emph{inhabited} if its truncation has an element, and \emph{pointed}
  if an element of it is given.
\item Set quotients, in the sense of \Cref{sec:quotients}, which the
  main results do not need.
\item Replacement, a condition on the size of images, explained in
  \Cref{sec:quotients}, which we assume only in
  \Cref{prop:set-truncation-of-universe}.
\end{enumerate}
The main theorem, \Cref{thm:more-groups}, assumes univalence and
propositional truncations. \Cref{sec:discussion} opens with the
assumptions of each section. We assume neither excluded middle nor
the axiom of choice, nor, except in~\Cref{prop:powerset-resizing},
propositional resizing. \emph{Excluded
middle} for a universe~$\UU$ says that $P + \neg P$ for every
proposition $P$ in~$\UU$, and \emph{propositional resizing} says that
every proposition in $\UU^+$ has a copy in~$\UU$, in the sense of the
next subsection.

These principles fall into three classes. The first is Martin-L\"of type
theory itself, the setting of \Cref{sec:more-types,sec:more-egroups}.
The second consists of univalence and propositional truncations,
together with set quotients and replacement, which hold in the cubical
set model, constructed in a constructive
metatheory~\cite{CohenEtAl2018,CoquandHuberMortberg2018}. The third
consists of excluded middle and propositional resizing, which we discuss
in \Cref{sec:discussion}. They hold in the simplicial set model,
constructed in a classical metatheory~\cite{KapulkinLumsdaine2021}.

\subsection{Size}

The results of this paper compare a universe with its successor, and
for this we use the following notions of size, which are those
of~\cite{deJongEscardo2023}.

\begin{definition}
  A \emph{copy} of a type $X$ in a universe $\UU$ is a type in $\UU$
  equivalent to~$X$, and the type $X$ \emph{is $\UU$-small} if it has
  such a copy:
  \[
    \Sigma_{Y : \UU}\, (Y \simeq X).
  \]
\end{definition}

Every type in $\UU$ is $\UU$-small, and more generally
$(\UU \sqcup \VV)$-small for every~$\VV$, because
$X \simeq \Lift{\VV} X$. Under univalence, being $\UU$-small is a
property of a type, and for a proposition this already follows from
function and propositional extensionality. A type equivalent to a
$\UU$-small type is $\UU$-small, a sum of $\UU$-small types indexed by a
$\UU$-small type is $\UU$-small, and the propositional truncation of a
$\UU$-small type is $\UU$-small. A decidable proposition is $\UU$-small
for every universe~$\UU$, being equivalent to the empty type or to the
unit type of~$\UU$.

\begin{definition}
  A map $f : X \to Y$ \emph{is
  $\UU$-small}~\cite[Definition~10]{FSCDversion},
  \cite[Definition~2.11]{deJongEscardo2023} if all its fibers are
  $\UU$-small:
  \[
    \Pi_{y : Y}\, (\text{the type $\fib{f}{y}$ is $\UU$-small}).
  \]
\end{definition}

A type $X$ is \emph{locally $\UU$-small} if the type $x = y$ is
$\UU$-small for all $x$ and~$y$ in~$X$. The construction of
\Cref{sec:free-group-resized} uses this condition, which holds for
the type of ordinals by \Cref{lem:ordinal-univalence}.

\begin{lemma}
  \label{lem:size-contravariance}
  Let $f : X \to Y$ be a $\UU$-small map. If $Y$ is $\UU$-small, then
  so is~$X$.
\end{lemma}

\begin{proof}
  Let $Y'$ be a type in $\UU$ with an equivalence $g : Y' \simeq Y$,
  and for each $y : Y$ let $F\,y$ be a type in~$\UU$ equivalent to
  $\fib{f}{y}$. Then
  \[
    X \;\simeq\; \bigl(\Sigma_{y : Y}\, \fib{f}{y}\bigr)
      \;\simeq\; \bigl(\Sigma_{y' : Y'}\, F\,(g\,y')\bigr),
  \]
  and the right-hand side is a type in~$\UU$.
\end{proof}

\Cref{lem:size-contravariance} needs a $\UU$-small map, and an embedding
does not suffice. For a proposition $P$ in $\UU^+$, the unique map
$P \to \One$ is an embedding into a type in~$\UU$, while the
$\UU$-smallness of $P$ is precisely propositional resizing for~$P$,
which we do not assume. The domain of an embedding into a $\UU$-small
type therefore need not be $\UU$-small, and so
\Cref{sec:size-of-insertion} establishes that the insertion of
generators of the free group is a $\UU$-small map, and not only an
embedding.

\subsection{Set quotients and replacement}
\label{sec:quotients}

We work with set quotients that may live in a higher universe than the
type and the relation, as measured by a function $\ell$ from universes
to universes. In our applications, $\ell\,\UU = \UU$ or
$\ell\,\UU = \UU^+$.

\begin{definition}
  \label{def:general-set-quotients}
  \emph{Set quotients with universe function $\ell$} assign to every
  type $Y$ in~$\UU$ and every proposition-valued equivalence relation
  $R$ on $Y$ with values in~$\VV$ a set $Y/R$ in $\UU \sqcup \ell\,\VV$
  and a map $\eta_R : Y \to Y/R$ that identifies related elements, such
  that for every set $Z$, in any universe, and every map $f : Y \to Z$
  that identifies related elements, there is a unique
  $\bar f : Y/R \to Z$ with $\bar f\,(\eta_R\,y) = f\,y$ for every
  $y : Y$. The quotients are \emph{effective} if
  $\eta_R\,y = \eta_R\,y'$ implies $y \mathrel{R} y'$.
\end{definition}

The universal property has the following consequence, which we call
\emph{quotient induction}. If a proposition-valued family on $Y/R$
holds at $\eta_R\,y$ for every $y : Y$, then it holds on all
of~$Y/R$.

We use two instances. The first, \emph{set quotients}, has
$\ell\,\VV = \VV$, so that $Y/R$ is in $\UU \sqcup \VV$. Set quotients
give propositional truncations, under function extensionality, by taking
the quotient by the relation that relates any two elements, and they
are effective, under function and propositional extensionality. The
other instance, with $\ell\,\VV = \VV^+$, can be constructed from
propositional truncations and function and propositional
extensionality, by taking $Y/R$ to be the image of the map
$Y \to (Y \to \Omega_{\VV})$ that sends $y$ to the equivalence class
of~$y$, and these are effective. Set quotients can also be constructed
from \emph{set replacement}, which says that the image of a map from a
$\UU$-small type to a set whose identity types are $\VV$-small is
$(\UU \sqcup \VV)$-small, and conversely~\cite{deJongEscardo2023}.

\emph{Replacement} says that the image of a map from a $\UU$-small type
to a locally $\UU$-small type is $\UU$-small~\cite{Rijke2017}. For maps
into sets, this is an instance of set replacement. Replacement in type
theory is named after the axiom of replacement of set theory, but it is
a modest assumption. It holds whenever the universes are closed under
pushouts~\cite{Rijke2017,Rijke2025}, as discussed by
Christensen~\cite{christensen2024}, and its restriction to sets, set
replacement, is equivalent to the existence of set quotients. We assume
replacement only in \Cref{prop:set-truncation-of-universe}.

\section{More types in the next universe}
\label{sec:more-types}

We work in this section in Martin-L\"of type theory with W-types,
without univalence or any other axiom. The one exception is the side
remark on the uniqueness of universe embeddings, which assumes
univalence.

Every type $X$ in a universe $\UU$ has a copy in the next
universe~$\UU^+$, namely the type $\Lift{\UU^+} X$ of
\Cref{sec:setting}, and the map $\liftmap : X \to \Lift{\UU^+} X$ is an
equivalence with inverse $\lowermap$.
The universe $\UU$, which is a type in~$\UU^+$, has no copy in~$\UU$.
This goes back to Coquand's paradox of trees~\cite{coquand:trees}. We
use a generalization of Lawvere's fixed point
theorem~\cite{lawvere:diagonal} in which equality is replaced by an
arbitrary relation. The generalization is due to
Ramesh~\cite[Corollary~4.14]{ramesh:introspective} and is also stated
by Hanson~\cite{hanson:lawvere}, and we use it in the following form.

\begin{lemma}
  \label{lem:lawvere-retract}
  Let $A$ and $X$ be types, let ${\approx} : X \to X \to \VV$ be a
  relation, and let
  \[
    r : A \to (A \to X), \qquad s : (A \to X) \to A
  \]
  be maps with $r\,(s\,g)\,a \approx g\,a$ for all $g : A \to X$ and
  $a : A$. Then for every map $f : X \to X$ there is $x : X$ with
  $x \approx f\,x$.
\end{lemma}

\begin{proof}
  Define $g : A \to X$ by $g\,a = f\,(r\,a\,a)$, and let
  $x = r\,(s\,g)\,(s\,g)$. Then $x \approx g\,(s\,g)$ by the
  assumption on $r$ and~$s$, and $g\,(s\,g) = f\,x$ by the definition
  of~$g$.
\end{proof}

We apply the lemma to the universe with type equivalence as the
relation.

\begin{lemma}
  \label{lem:universe-not-retract}
  There is no type $A$ in $\UU$ with maps $S : \UU \to A$ and
  $T : A \to \UU$ such that $T\,(S\,X) \simeq X$ for every $X : \UU$.
\end{lemma}

\begin{proof}
  We derive a contradiction from such data, where $\rho_X$ is the given
  equivalence $T\,(S\,X) \simeq X$. Consider the W-type
  $\W = \W_{a : A}\, T\,a$, which lives in~$\UU$, and define
  \[
    r : \W \to (\W \to \UU), \qquad s : (\W \to \UU) \to \W
  \]
  by
  \[
    r\,(\ssup\,(a, \varphi))\,w = \fib{\varphi}{w}, \qquad
    s\,g = \ssup\,(S\,X_g,\ \mathrm{pr}_1 \circ \rho_{X_g}),
  \]
  where $X_g = \Sigma_{w : \W}\, g\,w$ and $\mathrm{pr}_1 : X_g \to \W$
  is the first projection. For all $g : \W \to \UU$ and $w : \W$, we
  have
  \[
    r\,(s\,g)\,w \;=\; \fib{(\mathrm{pr}_1 \circ \rho_{X_g})}{w}
    \;\simeq\; \fib{\mathrm{pr}_1}{w} \;\simeq\; g\,w,
  \]
  because $\rho_{X_g}$ is an equivalence and because the fibers of the
  first projection of a sum type are equivalent to the summands. Hence
  \Cref{lem:lawvere-retract}, with the map $B \mapsto \neg B$ for~$f$,
  gives a type $B$ in~$\UU$ with $B \simeq \neg B$, which is a
  contradiction.
\end{proof}

\begin{corollary}
  \label{cor:universe-no-copy}
  The universe $\UU$ has no copy in~$\UU$, that is, there is no type
  $U$ in~$\UU$ with $U \simeq \UU$.
\end{corollary}

\begin{proof}
  An equivalence $S : \UU \to U$ with $U$ in~$\UU$ and its inverse $T$
  satisfy $T\,(S\,X) = X$, and hence $T\,(S\,X) \simeq X$, for every
  $X : \UU$, which is impossible by \Cref{lem:universe-not-retract}.
\end{proof}

We now consider maps from $\UU$ to $\UU^+$ that take each type to a
copy of it.

\begin{definition}
  A map $f : \UU \to \VV$ is a \emph{universe embedding} if it takes
  every type to a copy of it:
  \[
    \Pi_{X : \UU}\, (f\,X \simeq X).
  \]
\end{definition}

The map $\Lift{\VV} : \UU \to \UU \sqcup \VV$ is a universe
embedding.
Under univalence, any two universe embeddings $\UU \to \VV$ are
equal, and every universe embedding is an embedding, which is to say
that its fibers are propositions.

\begin{theorem}
  No universe embedding $f : \UU \to \UU^+$ has a section. In
  particular, no universe embedding $\UU \to \UU^+$ is an equivalence,
  and neither is $\Lift{\UU^+} : \UU \to \UU^+$.
\end{theorem}

\begin{proof}
  Let $s : \UU^+ \to \UU$ be a section of~$f$, and let $X = s\,\UU$.
  Then $X \simeq f\,X = f\,(s\,\UU) = \UU$, which is impossible by
  \Cref{cor:universe-no-copy}. The other two claims follow, because
  every equivalence has a section.
\end{proof}

\section{More sets in the next universe}
\label{sec:more-sets}

Under univalence, the universe $\UU$ is not a set, and so
\Cref{cor:universe-no-copy} does not give a set in~$\UU^+$ with no
copy in~$\UU$.
In this section we show that the ordinals in~$\UU$ form a set
$\mathrm{Ord}_{\UU}$ in~$\UU^+$ with no copy in~$\UU$, using the
Burali-Forti argument.
It is locally $\UU$-small, which we use in
\Cref{sec:free-group-resized}. We work with ordinals as in the HoTT
book~\cite{hottbook}, and we assume univalence throughout the section.
Univalence is used in three ways for the type of ordinals. First, it
gives that $\mathrm{Ord}_{\UU}$ is a set, so that the ordinals in~$\UU$
form an ordinal in~$\UU^+$. Second, it identifies an ordinal with a
lower set of the ordinal of ordinals, in the Burali-Forti argument.
Third, it replaces the order of the ordinal of ordinals by an order
with values in~$\UU$. It is
also used through function and propositional extensionality. We then
show that the map that lifts sets to the next universe has no section
and that the type of sets in~$\UU$ has no copy in~$\UU$. If
propositional resizing holds, then the set of functions from $\UU$ to the
type $\Omega_{\UU}$ of propositions in~$\UU$ also has no copy in~$\UU$.
We close the section with two further sets in~$\UU^+$ with no copy
in~$\UU$, namely the type of iterative sets and, if images of
$\UU$-small types in locally $\UU$-small types are $\UU$-small, the set
truncation of the universe.

\subsection{Ordinals}

For a relation $<$ on a type $X$, an element $x : X$ is
\emph{accessible} if every $y < x$ is accessible, inductively.

\begin{definition}
  \label{def:ordinal}
  An \emph{ordinal} in $\UU$ is a type $X$ in $\UU$ equipped with a
  relation
  \[
    {<} : X \to X \to \UU
  \]
  that is
  \begin{enumerate}
  \item proposition-valued,
  \item transitive,
  \item extensional, in the sense that any two elements with the same
    predecessors are equal, and
  \item well founded, in the sense that every element is accessible.
  \end{enumerate}
  A relation with these four properties is a \emph{well-order}. The
  ordinals in~$\UU$ form a type $\mathrm{Ord}_{\UU}$ in~$\UU^+$, and we
  use the same notation for an ordinal and its underlying type, and $<$
  for the order of every ordinal.
\end{definition}

The HoTT book also requires the underlying type of an ordinal to be a
set, but this follows from extensionality and the fact that the order
is proposition-valued.
Being a well-order is a property, by function extensionality.

\begin{definition}
  An \emph{equivalence} of ordinals $\alpha$ and $\beta$, in possibly
  different universes, is an equivalence of their underlying types
  that preserves the order and whose inverse preserves the order. We
  write $\alpha \simeq_o \beta$ for the type of such equivalences.
\end{definition}

\begin{definition}
  A \emph{simulation} of an ordinal $\alpha$ in an ordinal $\beta$ is
  an order-preserving map $f : \alpha \to \beta$ whose image is an
  initial segment, in the sense that for all $x : \alpha$ and
  $y : \beta$ with $y < f\,x$ there is $x' < x$ with $f\,x' = y$.
\end{definition}

Simulations are closed under composition, and every equivalence of
ordinals is a simulation.

\begin{lemma}
  \label{lem:at-most-one-simulation}
  Any two simulations of an ordinal $\alpha$ in an ordinal $\beta$
  are pointwise equal. Hence the type $\alpha \simeq_o \beta$ is a
  proposition.
\end{lemma}

\begin{proof}
  Let $f$ and $g$ be simulations of $\alpha$ in~$\beta$. We show that
  $f\,x = g\,x$ by induction on the accessibility of~$x$. By
  extensionality of the order of~$\beta$, it is enough to show that
  $f\,x$ and $g\,x$ have the same predecessors. If $y < f\,x$, then
  $y = f\,x'$ for some $x' < x$, and $f\,x' = g\,x'$ by the induction
  hypothesis, and $g\,x' < g\,x$ because $g$ preserves the order,
  so that $y < g\,x$. The other direction is symmetric.

  For the second claim, an equivalence of ordinals is a simulation,
  and being an equivalence and preserving the order, for the map and
  for its inverse, are properties, so that two equivalences of
  ordinals with the same underlying map are equal.
\end{proof}

\begin{lemma}
  \label{lem:ordinal-univalence}
  For ordinals $\alpha$ and $\beta$ in the same universe~$\UU$, the
  canonical map
  \[
    (\alpha = \beta) \to (\alpha \simeq_o \beta)
  \]
  is an equivalence. Hence the type $\mathrm{Ord}_{\UU}$ is a
  locally $\UU$-small set.
\end{lemma}

\begin{proof}
  We construct a map in the converse direction. An equivalence of
  ordinals $\alpha \simeq_o \beta$ gives an identification of the
  underlying types, by univalence. The two orders correspond to each
  other under this identification, because they are proposition-valued
  and logically equivalent, and so they are identified over it, by
  propositional and function extensionality. Being a well-order is a
  property, and hence $\alpha = \beta$. This map is a section of the
  canonical map, because the type $\alpha \simeq_o \beta$ is a
  proposition by \Cref{lem:at-most-one-simulation}. To see that the
  canonical map is an equivalence, fix $\alpha$ and let $\beta$ range
  over $\mathrm{Ord}_{\UU}$. The canonical maps and their sections
  induce maps between the sums $\Sigma_{\beta}\, (\alpha = \beta)$ and
  $\Sigma_{\beta}\, (\alpha \simeq_o \beta)$, which exhibit the second
  sum as a retract of the first. The first sum is
  contractible~\cite[Lemma~3.11.8]{hottbook}, and hence so is the
  second~\cite[Lemma~3.11.7]{hottbook}, and so the map between the
  sums induced by the canonical maps is an equivalence. A family of
  maps is a family of equivalences if the map that it induces between
  the sums is an equivalence~\cite[Theorem~4.7.7]{hottbook}, and so the
  canonical map is an equivalence.

  Since the type $\alpha \simeq_o \beta$ is a proposition, so is
  $\alpha = \beta$, which says that the type of ordinals is a set. It
  is locally $\UU$-small, because $\alpha \simeq_o \beta$ lives
  in~$\UU$.
\end{proof}

The \emph{lower set} of an element $a$ of an ordinal $\alpha$ is the
ordinal
\[
  \alpha \mathbin{\downarrow} a \;:\equiv\; \Sigma_{x : \alpha}\, (x < a)
\]
with the order inherited from~$\alpha$. The first projection is a
simulation of $\alpha \mathbin{\downarrow} a$ in~$\alpha$.

\begin{lemma}
  \label{lem:iterated-lower-set}
  Let $a$ and $b$ be elements of an ordinal $\alpha$ with $l : b < a$.
  Then two successive lower sets give one:
  \[
    (\alpha \mathbin{\downarrow} a) \mathbin{\downarrow} (b, l)
    \;=\; \alpha \mathbin{\downarrow} b.
  \]
\end{lemma}

\begin{proof}
  An element of the left-hand side is a pair $((x, m), n)$ with
  $m : x < a$ and $n : x < b$, and an element of the right-hand side
  is a pair $(x, n)$ with $n : x < b$. The two maps that forget $m$
  and that supply it by transitivity are mutually inverse, because
  the order is proposition-valued, and both preserve the order, which
  is inherited from $\alpha$ on both sides. The two lower sets are
  therefore equal, by \Cref{lem:ordinal-univalence}.
\end{proof}

\begin{lemma}
  \label{lem:lower-set-lc}
  Let $a$ and $b$ be elements of an ordinal $\alpha$. If
  $\alpha \mathbin{\downarrow} a = \alpha \mathbin{\downarrow} b$,
  then $a = b$.
\end{lemma}

\begin{proof}
  The identification gives a simulation $h$ of
  $\alpha \mathbin{\downarrow} a$ in $\alpha \mathbin{\downarrow} b$.
  Composing $h$ with the inclusion of
  $\alpha \mathbin{\downarrow} b$ in~$\alpha$ gives a simulation of
  $\alpha \mathbin{\downarrow} a$ in~$\alpha$, which agrees with the
  inclusion of $\alpha \mathbin{\downarrow} a$ in~$\alpha$ by
  \Cref{lem:at-most-one-simulation}. Hence every $x < a$ satisfies
  $x < b$. By symmetry, every $x < b$ satisfies $x < a$, and so
  $a = b$ by extensionality.
\end{proof}

\begin{theorem}
  The type $\mathrm{Ord}_{\UU}$, with the relation
  \[
    \alpha \lhd \beta \;:\equiv\; \Sigma_{b : \beta}\, (\alpha = \beta \mathbin{\downarrow} b),
  \]
  which takes values in~$\UU^+$, is an ordinal in~$\UU^+$.
\end{theorem}

\begin{proof}
  This is~\cite[Theorem 10.3.20]{hottbook}.
\end{proof}

We write $\mathrm{OO}_{\UU}$ for this ordinal.

\begin{lemma}
  \label{lem:resized-order}
  For all ordinals $\alpha$ and $\beta$ in~$\UU$,
  \[
    (\alpha \lhd \beta) \simeq \Sigma_{b : \beta}\, (\alpha \simeq_o \beta \mathbin{\downarrow} b),
  \]
  and the right-hand side lives in~$\UU$.
\end{lemma}

\begin{proof}
  By \Cref{lem:ordinal-univalence} applied to $\alpha$ and
  $\beta \mathbin{\downarrow} b$ for each $b : \beta$.
\end{proof}

\begin{lemma}
  \label{lem:ordinals-are-lower-sets}
  Every ordinal $\alpha$ in $\UU$ is equivalent to the lower set
  $\mathrm{OO}_{\UU} \mathbin{\downarrow} \alpha$.
\end{lemma}

\begin{proof}
  An element of $\mathrm{OO}_{\UU} \mathbin{\downarrow} \alpha$ is a
  triple $(\beta, x, p)$ with $x : \alpha$ and
  $p : \beta = \alpha \mathbin{\downarrow} x$. The maps
  \[
    x \mapsto (\alpha \mathbin{\downarrow} x,\, x,\, \mathrm{refl}),
    \qquad (\beta, x, p) \mapsto x
  \]
  are mutually inverse. The composite of the first map followed by the
  second is the identity by definition, and the other composite is the
  identity by induction on~$p$. The
  first map preserves the order by \Cref{lem:iterated-lower-set},
  because if $x < y$ then
  $\alpha \mathbin{\downarrow} x
   = (\alpha \mathbin{\downarrow} y) \mathbin{\downarrow} (x, l)$,
  where $l : x < y$, which says that
  $\alpha \mathbin{\downarrow} x \lhd \alpha \mathbin{\downarrow} y$.
  The second map preserves the order, because if
  $\alpha \mathbin{\downarrow} x \lhd \alpha \mathbin{\downarrow} y$,
  then $\alpha \mathbin{\downarrow} x
  = (\alpha \mathbin{\downarrow} y) \mathbin{\downarrow} (z, l)$ for
  some $z < y$, which equals $\alpha \mathbin{\downarrow} z$ by
  \Cref{lem:iterated-lower-set}, and so $x = z$ by
  \Cref{lem:lower-set-lc}, giving $x < y$.
\end{proof}

\subsection{The Burali-Forti argument}

\begin{theorem}[Burali-Forti]
  \label{thm:burali-forti}
  No ordinal in~$\UU$ is equivalent to $\mathrm{OO}_{\UU}$.
\end{theorem}

\begin{proof}
  Suppose $\alpha$ is an ordinal in~$\UU$ with
  $\alpha \simeq_o \mathrm{OO}_{\UU}$. Composing the inverse of this
  equivalence with the equivalence
  $\alpha \simeq_o \mathrm{OO}_{\UU} \mathbin{\downarrow} \alpha$ of
  \Cref{lem:ordinals-are-lower-sets}, we get
  $\mathrm{OO}_{\UU} \simeq_o \mathrm{OO}_{\UU} \mathbin{\downarrow} \alpha$.
  These are ordinals in the same universe~$\UU^+$, and so
  \Cref{lem:ordinal-univalence} gives
  $\mathrm{OO}_{\UU} = \mathrm{OO}_{\UU} \mathbin{\downarrow} \alpha$,
  which says that $\mathrm{OO}_{\UU} \lhd \mathrm{OO}_{\UU}$. But the
  order of an ordinal is irreflexive, by well-foundedness.
\end{proof}

To conclude that the type $\mathrm{Ord}_{\UU}$ has no copy in~$\UU$,
we need to transport the order of $\mathrm{OO}_{\UU}$ to such a copy.
Univalence does not apply here, because the copy and
$\mathrm{Ord}_{\UU}$ live in different universes, and so their
identity type cannot be formed. We use the resized order of
\Cref{lem:resized-order} instead.

\begin{lemma}
  \label{lem:transfer-structure}
  Let $\alpha$ be an ordinal in a universe~$\VV$, and let $X$ be a
  type in~$\UU$ with an equivalence $f : X \simeq \alpha$. If the
  order of~$\alpha$ is pointwise equivalent to a relation
  ${<'} : \alpha \to \alpha \to \UU$, then there is an ordinal
  structure on~$X$ that makes $f$ an equivalence of ordinals.
\end{lemma}

\begin{proof}
  We transport the four conditions of \Cref{def:ordinal} twice, first
  from the order of $\alpha$ to the relation $<'$ on the same type,
  and then from $<'$ to the relation
  \[
    x \prec y \;:\equiv\; f\,x <' f\,y
  \]
  on~$X$, which takes values in~$\UU$. The first three conditions
  transport directly, because the two relations of the first step are
  pointwise equivalent, and because $f$ is an equivalence in the
  second step. For well-foundedness, accessibility transports by
  induction on accessibility, in both steps. The map $f$ and its
  inverse preserve the order, because the two relations on $\alpha$
  are pointwise equivalent and $f$ is an equivalence.
\end{proof}

\begin{theorem}
  \label{thm:ordinals-no-copy}
  The type $\mathrm{Ord}_{\UU}$ has no copy in~$\UU$.
\end{theorem}

\begin{proof}
  Given a type $X$ in $\UU$ with $X \simeq \mathrm{Ord}_{\UU}$,
  \Cref{lem:transfer-structure,lem:resized-order} give an ordinal
  structure on~$X$ that makes it equivalent to $\mathrm{OO}_{\UU}$,
  which is impossible by \Cref{thm:burali-forti}.
\end{proof}

By \Cref{lem:ordinal-univalence,thm:ordinals-no-copy}, the type
$\mathrm{Ord}_{\UU}$ is a locally $\UU$-small set in~$\UU^+$ with no
copy in~$\UU$. These are the only properties of the type of ordinals
that we use in the proof of~\Cref{thm:more-groups}. We know two further
types with the same three properties, namely the type of iterative sets,
in \Cref{sec:iterative-sets}, and, if images of $\UU$-small types in
locally $\UU$-small types are $\UU$-small, the set truncation of the
universe, in \Cref{sec:set-truncation-of-universe}.

\begin{remark}
  \label{rem:resizing-locally-small}
  Under propositional resizing, every set in~$\UU^+$ is locally
  $\UU$-small, because its identity types are propositions
  in~$\UU^+$. Excluded middle, which is consistent with our
  assumptions, gives propositional resizing, and hence it is
  consistent that every set in~$\UU^+$ is locally $\UU$-small.
  Because we do not assume propositional resizing, local smallness is
  a hypothesis of \Cref{thm:large-group-from-set}.
\end{remark}

\subsection{More sets in the next universe}

For the type of sets in~$\UU$, we write
$\hSet{\UU} :\equiv \Sigma_{X : \UU}\, (\text{$X$ is a set})$. The map
$\Lift{\VV} : \hSet{\UU} \to \hSet{\UU \sqcup \VV}$ sends a set $X$
to $\Lift{\VV} X$, which is a set because it is equivalent to~$X$.

\begin{proposition}
  \label{prop:lift-hset-no-section}
  The map $\Lift{\UU^+} : \hSet{\UU} \to \hSet{\UU^+}$ has no section,
  and so is not an equivalence.
\end{proposition}

\begin{proof}
  Given a section~$s$, let $X$ be the underlying type of
  $s\,\mathrm{Ord}_{\UU}$, where $\mathrm{Ord}_{\UU}$ is regarded as a
  set in~$\UU^+$ by \Cref{lem:ordinal-univalence}. Then
  $X \simeq \Lift{\UU^+} X = \mathrm{Ord}_{\UU}$, contradicting
  \Cref{thm:ordinals-no-copy}.
\end{proof}

This does not show that there is no equivalence $\hSet{\UU} \simeq
\hSet{\UU^+}$ at all, since such an equivalence need not take each set
to a copy of it. Excluded middle, which is consistent with our
assumptions, gives an automorphism of $\hSet{\UU}$ that swaps the empty
set and the one-point set and fixes all other sets.
The following theorem shows that there is no equivalence $\hSet{\UU}
\simeq \hSet{\UU^+}$. Its first claim is the counterpart for sets
of~\Cref{cor:universe-no-copy}.

\begin{theorem}
  \label{thm:sets-no-copy}
  The type $\hSet{\UU}$ of sets in~$\UU$ has no copy in~$\UU$. Hence
  there is no equivalence $\hSet{\UU} \simeq \hSet{\UU^+}$.
\end{theorem}

\begin{proof}
  Suppose that $\hSet{\UU}$ is $\UU$-small. We show that
  $\mathrm{Ord}_{\UU}$ is also $\UU$-small, which is impossible
  by~\Cref{thm:ordinals-no-copy}. We use that $\UU$-small types are
  closed under sums and function types.

  A proposition in~$\UU$ is a set $X$ in~$\UU$ such that $X$ is a
  proposition, and this condition lives in~$\UU$. Hence the type
  $\Omega_{\UU}$ of propositions in~$\UU$ is $\UU$-small. The underlying
  type of an ordinal is a set, and so an ordinal in~$\UU$ is given by a
  set $X$ in~$\UU$ and a function $X \to X \to \Omega_{\UU}$ that
  satisfies the last three conditions of~\Cref{def:ordinal}, which also
  live in~$\UU$. Hence $\mathrm{Ord}_{\UU}$ is $\UU$-small.

  For the second claim, the type $\hSet{\UU}$ is in~$\UU^+$, and so an
  equivalence $\hSet{\UU} \simeq \hSet{\UU^+}$ would give a copy
  of~$\hSet{\UU^+}$ in~$\UU^+$, which is impossible by the first claim
  applied to the universe~$\UU^+$.
\end{proof}

Another set in~$\UU^+$ is the type $\UU \to \Omega_{\UU}$ of predicates
on the universe. We show that it has no copy in~$\UU$ under propositional
resizing. We return to this type, without resizing, in~\Cref{q:powerset}.

\begin{proposition}
  \label{prop:powerset-resizing}
  Assume propositional truncations and propositional resizing. Then the
  type $\UU \to \Omega_{\UU}$ is a set in~$\UU^+$ with no copy in~$\UU$.
\end{proposition}

\begin{proof}
  The type $\UU \to \Omega_{\UU}$ is a set, because $\Omega_{\UU}$ is.

  Suppose that $\UU \to \Omega_{\UU}$ is $\UU$-small. By propositional
  resizing, a type in $\UU^+$ that embeds in a $\UU$-small type is
  $\UU$-small, because the fibers of an embedding are propositions. Hence
  $\Omega_{\UU}$ is $\UU$-small, because it embeds in
  $\UU \to \Omega_{\UU}$ as the constant functions. As in the previous
  proof, it follows that the type $W_X$ of well-orders on a type $X$
  in~$\UU$ is $\UU$-small.

  Let $c : \mathrm{Ord}_{\UU} \to (\UU \to \Omega_{\UU})$ be the map
  that sends an ordinal $\alpha$ to the function $Y \mapsto \lVert
  \alpha \simeq Y \rVert$. We show that the fibers of~$c$ are
  $\UU$-small. Then $\mathrm{Ord}_{\UU}$ is $\UU$-small
  by~\Cref{lem:size-contravariance}, which
  contradicts~\Cref{thm:ordinals-no-copy}.

  It is enough to show that a fiber $T$ of $c$ is $\UU$-small if it is
  inhabited, because $T$ is equivalent to
  $\Sigma_{t : \lVert T \rVert}\, T$, and $\lVert T \rVert$ is
  $\UU$-small by propositional resizing. Since being $\UU$-small is a
  property, we can consider the fiber over $c\,\alpha$ for an
  ordinal~$\alpha$. Let $X$ be the
  underlying type of~$\alpha$. We map an ordinal $\beta$ in this fiber to
  the function $W_X \to \Omega_{\UU}$ that sends $w$ to the proposition
  $(X, w) \simeq_o \beta$. The underlying type of $\beta$ is equivalent
  to~$X$, in an unspecified way, and so, by univalence, $(X, w) = \beta$
  for an unspecified~$w$. Hence $\beta$ is determined by this function,
  and so the fiber embeds in the $\UU$-small type
  $W_X \to \Omega_{\UU}$.
\end{proof}

\subsection{Iterative sets}
\label{sec:iterative-sets}

An \emph{iterative set}, in the sense of
Gylterud~\cite{gylterud2018}, is an element $\ssup\,(X, \varphi)$ of
the W-type $\W_{X : \UU}\, X$ such that $\varphi$ is an embedding and
$\varphi\,x$ is an iterative set for every $x : X$. We write
$\mathbb{V}$ for the type of iterative sets. Being an iterative set is
a property, by induction on the tree, and hence the inclusion of
$\mathbb{V}$ in the W-type is an embedding. For an embedding
$\varphi : X \to \mathbb{V}$, we also write $\ssup\,(X, \varphi)$ for
the iterative set obtained by composing $\varphi$ with this inclusion.
Gylterud's iterative sets are a modification, for univalent type theory,
of the iterative sets of Aczel~\cite{aczel:1978}, which were originally
defined in pure Martin-L\"of type theory.

\begin{proposition}
  The type $\mathbb{V}$ of iterative sets is a locally $\UU$-small set
  in~$\UU^+$ with no copy in~$\UU$.
\end{proposition}

\begin{proof}
  By univalence, the identity type of two iterative sets
  $\ssup\,(X, \varphi)$ and $\ssup\,(Y, \gamma)$ is equivalent to the
  type of equivalences $e : X \simeq Y$ with
  $\varphi = \gamma \circ e$~\cite{gylterud2018}. This type is a
  proposition, because the fibers of the embedding $\gamma$ are
  propositions, and hence $\mathbb{V}$ is a set.

  For local smallness, we define a relation $\approx$ on $\mathbb{V}$
  with values in~$\UU$, by induction, by
  \[
    \ssup\,(X, \varphi) \approx \ssup\,(Y, \gamma)
    \;:\equiv\;
    \Sigma_{e : X \simeq Y}\, \Pi_{x : X}\,
    \varphi\,x \approx \gamma\,(e\,x).
  \]
  By induction and function extensionality, the type $A \approx B$ is
  equivalent to the type $A = B$ for all iterative sets $A$ and~$B$.

  For iterative sets $B$ and $A = \ssup\,(X, \varphi)$, we write
  $B \in A$ for the fiber of $\varphi$ over~$B$, which is a
  proposition because $\varphi$ is an embedding, and which is
  $\UU$-small because $\mathbb{V}$ is locally $\UU$-small. Suppose
  that $f : X \to \mathbb{V}$ is an equivalence with $X$ in~$\UU$.
  Then $\ssup\,(X, f)$ is an iterative set, and every iterative set is
  a member of it. Let $X'$ be a copy in~$\UU$ of the type of elements
  $x : X$ with $\neg (f\,x \in f\,x)$, and let $g : X' \to \mathbb{V}$
  be the composite of the equivalence of this copy with the first
  projection and with~$f$. Then $g$ is an embedding, so that
  $R :\equiv \ssup\,(X', g)$ is an iterative set, and $B \in R$ if and
  only if $\neg (B \in B)$, for every iterative set~$B$. In
  particular, $R \in R$ if and only if $\neg (R \in R)$, which is
  impossible.
\end{proof}

The argument that $\mathbb{V}$ has no copy in~$\UU$ is Russell's
rather than Burali-Forti's.

\subsection{The set truncation of the universe}
\label{sec:set-truncation-of-universe}

Recall from \Cref{sec:quotients} that replacement says that the image of
a map from a $\UU$-small type to a locally $\UU$-small type is
$\UU$-small, and that it holds, for example, when the universes are
closed under pushouts.

\begin{proposition}
  \label{prop:set-truncation-of-universe}
  The set truncation of the universe~$\UU$ is a locally $\UU$-small
  set in~$\UU^+$, and, if replacement holds, it has no copy in~$\UU$.
\end{proposition}

\begin{proof}
  Write $\lvert X \rvert$ for the image of a type $X$ in the set
  truncation of~$\UU$, which is a set by construction. The identity
  type $\lvert X \rvert = \lvert Y \rvert$ is equivalent to the
  propositional truncation of the type
  $X = Y$~\cite[Theorem 7.3.12]{hottbook}, which is $\UU$-small,
  because $X = Y$ is equivalent to $X \simeq Y$ by univalence. For
  local smallness it suffices to consider elements of the form
  $\lvert X \rvert$, because being $\UU$-small is a property.

  Assume replacement. By a result of
  Christensen~\cite[Theorem 2.6]{christensen2024}, a locally
  $\UU$-small type whose set truncation is $\UU$-small is then itself
  $\UU$-small. The universe $\UU$ is locally $\UU$-small, by
  univalence, and so a copy in~$\UU$ of the set truncation of~$\UU$
  would give a copy of~$\UU$, which does not exist by
  \Cref{cor:universe-no-copy}.
\end{proof}

\section{More pointed types, magmas and monoids in the next universe}
\label{sec:more-magmas-and-monoids}

The argument of \Cref{prop:lift-hset-no-section} applies to any kind
of structure that the type of ordinals has and that can be transported
along the lifting of types to a higher universe. We assume univalence
throughout the section.

Let $S$ be a family of types $S\,X$ in~$\UU$, indexed by types $X$
in~$\UU$, for every universe~$\UU$, and write
\[
  \mathcal{S}_{\UU} \;:\equiv\; \Sigma_{X : \UU}\, S\,X
\]
for the type of types in~$\UU$ equipped with $S$-structure. Suppose we
are given, for all universes $\UU$ and~$\VV$, a map
$S\,X \to S\,(\Lift{\VV} X)$ for every $X : \UU$. Together with
$\Lift{\VV}$ on the underlying types, it gives a map
\[
  \Lift{\VV} : \mathcal{S}_{\UU} \to \mathcal{S}_{\UU \sqcup \VV}.
\]

\begin{proposition}
  If the type $\mathrm{Ord}_{\UU}$ has $S$-structure for every
  universe~$\UU$, then the map
  $\Lift{\UU^+} : \mathcal{S}_{\UU} \to \mathcal{S}_{\UU^+}$ has no
  section, and so is not an equivalence.
\end{proposition}

\begin{proof}
  Given a section $s$, let $X$ be the underlying type of
  $s\,(\mathrm{Ord}_{\UU}, t)$, where $t$ is the given $S$-structure on
  $\mathrm{Ord}_{\UU}$. Then
  $X \simeq \Lift{\UU^+} X = \mathrm{Ord}_{\UU}$, which contradicts
  \Cref{thm:ordinals-no-copy}.
\end{proof}

For the examples, recall that the sum $\alpha + \beta$ of two
ordinals is the ordinal whose underlying type is the sum of the
underlying types, with the order of $\alpha$ on the first summand,
the order of $\beta$ on the second, and every element of $\alpha$
below every element of~$\beta$. Addition is associative and has the
empty ordinal~$\Zero$ as a neutral element on both sides.

\begin{examples}
  \label{ex:more-structures}
  The map $\Lift{\UU^+} : \mathcal{S}_{\UU} \to \mathcal{S}_{\UU^+}$ is
  not an equivalence in each of the following cases.
  \begin{enumerate}
  \item
    Sets, with $S\,X$ the proposition that $X$ is a set. This
    gives \Cref{prop:lift-hset-no-section} again.
  \item
    Pointed types, with $S\,X :\equiv X$. The type of ordinals is
    pointed by the ordinal~$\Zero$.
  \item
    Types with a binary operation, with $S\,X :\equiv (X \to X \to X)$.
    The type of ordinals has ordinal addition.
  \item
    Magmas, with $S\,X$ the type of binary operations on~$X$
    together with the proposition that $X$ is a set. The type of
    ordinals is a set with ordinal addition.
  \item
    Monoids, with $S\,X$ the type of monoid structures on~$X$, which
    include the condition that $X$ is a set. The type of ordinals is
    a monoid under addition, with neutral element~$\Zero$.
  \end{enumerate}
\end{examples}

This method does not apply to groups, because any group structure on the
type of ordinals gives excluded middle, as we prove in
\Cref{sec:group-structure-on-ordinals}, and the same holds for two
further sets in~$\UU^+$ with no copy in~$\UU$, namely the type of
iterative sets and, if images of $\UU$-small types in locally
$\UU$-small types are $\UU$-small, the set truncation of the universe.
In \Cref{sec:more-groups} we instead construct the free group on the
type of ordinals.

\section{Types whose group structures give excluded middle}
\label{sec:group-structure-on-ordinals}

We work in this section in Martin-L\"of type theory with univalence. In
particular, propositional truncations are not used.

We prove that if the type of ordinals, the type of iterative sets or
the set truncation of the universe admits a group structure, then
excluded middle holds for~$\UU$. The argument adapts that
of~\cite[Section~3.2]{bels:parametricity}, which derives excluded
middle from any left-cancellable map $\UU \to \UU$ that takes the
unit type to the empty type. The following lemma isolates what is
needed of the three types.

\begin{lemma}
  \label{lem:group-structure-em}
  Let $X$ be a type with elements $x_0$ and $x_1$ and with a function
  \mbox{$\iota : \Omega_{\UU} \to X$} such that
  \begin{enumerate}
  \item\label{item:stable-point} $\neg\neg(x = x_0)$ implies
    $x = x_0$ for every $x : X$, and
  \item\label{item:detects-truth} a proposition $P$ in~$\UU$ holds if
    and only if $\iota\,P = x_1$.
  \end{enumerate}
  If $X$ admits a group structure, then excluded middle holds
  for~$\UU$.
\end{lemma}

\begin{proof}
  Write the group multiplicatively. The element
  $w = x_0 \cdot x_1^{-1}$ satisfies $w \cdot x_1 = x_0$, and
  multiplication on the left by $w$ is left-cancellable, because $w$
  has an inverse. We show that $\neg\neg P$ implies $P$ for every
  proposition $P$ in~$\UU$, and this double negation elimination gives
  excluded middle.

  If $P$ holds, then $\iota\,P = x_1$, and so
  $w \cdot \iota\,P = w \cdot x_1 = x_0$. So $P$ implies
  $w \cdot \iota\,P = x_0$, and hence $\neg\neg P$ implies
  $\neg\neg(w \cdot \iota\,P = x_0)$, which
  by~(\labelcref{item:stable-point}) implies
  $w \cdot \iota\,P = x_0 = w \cdot x_1$. Cancellation then gives
  $\iota\,P = x_1$, and $P$ holds by~(\labelcref{item:detects-truth}).
\end{proof}

\begin{theorem}
  \label{thm:group-structures-em}
  If any of the following types admits a group structure, then
  excluded middle holds for~$\UU$.
  \begin{enumerate}
  \item The type $\mathrm{Ord}_{\UU}$ of
    ordinals.
  \item The type $\mathbb{V}$ of
    iterative sets.
  \item The set truncation of the
    universe~$\UU$.
  \end{enumerate}
\end{theorem}

\begin{proof}
  We apply \Cref{lem:group-structure-em} in each case. In each case
  we show that $x = x_0$ holds if and only if a negation holds, which
  gives condition~(\labelcref{item:stable-point}) of the lemma, because
  $\neg\neg\neg A$ implies $\neg A$ for every type~$A$, and that
  $\iota\,P = x_1$ holds if and only if $P$ holds, which is
  condition~(\labelcref{item:detects-truth}).

  For the type of ordinals, every proposition $P$ in~$\UU$ is an
  ordinal when equipped with the empty order. This order is
  extensional because any two elements of $P$ are equal, and the other
  three conditions of \Cref{def:ordinal} follow from the emptiness of
  the order. We take this ordinal for $\iota\,P$, and we take
  $x_0 = \iota\,\Zero$ and $x_1 = \iota\,\One$. By
  \Cref{lem:ordinal-univalence}, an ordinal is equal to $x_0$ if and
  only if it has no element, and $\iota\,P = x_1$ if and only if $P$
  holds.

  For the type of iterative sets, an iterative set is an element
  $\ssup\,(X, \varphi)$ of the W-type $\W_{X : \UU}\, X$ such that
  $\varphi$ is an embedding and $\varphi\,x$ is an iterative set for
  every $x : X$. By univalence, two iterative sets
  $\ssup\,(X, \varphi)$ and $\ssup\,(Y, \gamma)$ are equal if and only
  if there is an equivalence $e : X \simeq Y$ with
  $\varphi = \gamma \circ e$. As in \Cref{sec:iterative-sets}, for an
  embedding $\varphi : X \to \mathbb{V}$ we write
  $\ssup\,(X, \varphi)$ for the iterative set obtained by composing
  $\varphi$ with the inclusion of $\mathbb{V}$ in the W-type. Let
  $x_0$ be the iterative set
  $\ssup\,(\Zero, \varphi)$ with $\varphi$ the unique function on the
  empty type. Then $\ssup\,(X, \varphi) = x_0$ if and only if $X$ has
  no element. We take $\iota\,P = \ssup\,(P, \varphi)$ with $\varphi$
  constantly~$x_0$, which is an embedding because $P$ is a proposition
  and $\mathbb{V}$ is a set, and we take $x_1 = \iota\,\One$. Then
  $\iota\,P = x_1$ if and only if $P \simeq \One$, which is to say
  that $P$ holds.

  For the set truncation of the universe, write $\lvert X \rvert$ for the
  image of a type $X$ in the set truncation of~$\UU$. We take
  $x_0 = \lvert \Zero \rvert$, $x_1 = \lvert \One \rvert$ and
  $\iota\,P = \lvert P \rvert$. Every function
  $\UU \to \Omega_{\UU}$ factors through the set truncation, because
  $\Omega_{\UU}$ is a set. Hence if $\lvert X \rvert = \lvert Y \rvert$,
  then $X$ has no element if and only if $Y$ has no element, and $X$
  is contractible if and only if $Y$ is contractible. By univalence,
  it follows that $\lvert X \rvert = x_0$ if and only if $X$ has no
  element, and that $\iota\,P = x_1$ if and only if $P$ holds.
  It suffices to consider $x$ of the form $\lvert X \rvert$ in
  condition~(\labelcref{item:stable-point}), because the condition is
  a proposition for each~$x$, the set truncation being a set.
\end{proof}

In \Cref{rem:group-structures-em-transfer} we extend this theorem with
further types whose group structures give excluded middle, and we
compare it with the free group on $\mathrm{Ord}_{\UU}$, which has a
group structure.

\section{More groups in the next universe}
\label{sec:more-groups}

We construct the free group on a type~$A$, following Mines, Richman
and Ruitenburg~\cite{mrr:1988}, as a quotient of a type of words
over~$\Two \times A$, by a set quotient that may raise the universe.
We show that the insertion of generators is an embedding when $A$ is a
set, and that it is a $\UU$-small map when moreover $A$ is
in~$\UU^+$ and locally $\UU$-small, first assuming set quotients and
then without this assumption. We then derive the main theorem, which
says that there is a group in~$\UU^+$ that is not isomorphic to any
group in~$\UU$.

\subsection{Groups}

\begin{definition}
  \label{def:group}
  A \emph{group} in $\UU$ is a set $G$ in $\UU$ equipped with an
  associative binary operation, written as juxtaposition, and an
  element $e$ that is neutral on both sides, such that every
  $g : G$ has an inverse:
  \[
    \Pi_{g : G}\, \Sigma_{g' : G}\, (g' g = e) \times (g g' = e).
  \]
  A \emph{homomorphism} of groups is a map $f$ of their underlying
  sets with $f\,(g h) = (f\,g)(f\,h)$ for all $g$ and~$h$, and an
  \emph{isomorphism} is a homomorphism that is an equivalence. We write
  $G \cong H$ for the type of isomorphisms, and use the same notation
  for a group and its underlying set.
\end{definition}

The data of a group are determined by the operation, since neutral
elements and inverses are unique when they exist, and a homomorphism
preserves the neutral element and inverses.

\begin{definition}
  \label{def:free-group}
  Let $A$ be a type in~$\UU$, and let $\VV$ and $\WW$ be universes. A
  \emph{free group on $A$ in $\VV$ with $\WW$-small generators} is a
  group $F$ in~$\VV$ together with a map $\eta : A \to F$, the
  \emph{insertion of generators}, such that
  \begin{enumerate}
  \item
    for every group $G$, in any universe, and every map
    $f : A \to G$, there is a unique homomorphism $\bar f : F \to G$
    with $\bar f\,(\eta\,a) = f\,a$ for every $a : A$, in other words:
    \begin{align*}
      & \text{the type }\ \Sigma_{\bar f : F \to G}\,
      (\text{$\bar f$ is a homomorphism}) \times
      \Pi_{a : A}\, (\bar f\,(\eta\,a) = f\,a) \\
      & \text{is contractible},
    \end{align*}
  \item \label{item:free-group-embedding}
    if $A$ is a set, then $\eta$ is an embedding, and
  \item
    if $A$ is a set, then $\eta$ is $\WW$-small.
  \end{enumerate}
\end{definition}

Only the first item is part of the usual notion of free group. The
other two are properties of the construction that follows. We need
the third in \Cref{sec:main-theorem}, and the second in the proof of
the third. The elements of~$A$ are the \emph{generators}, and the
phrase ``with $\WW$-small generators'' refers to the third condition,
which says that the insertion of generators is a $\WW$-small map.

\subsection{Words and reduction}
\label{sec:words-and-reduction}

Fix a type $A$ in~$\UU$. The \emph{letters} are the elements of
$X = \Two \times A$, which are the elements of~$A$ with a sign, and the
involution $x \mapsto \bar x$ complements the sign, so that $(0, a)$
stands for the generator~$a$ and $(1, a)$ for its formal inverse. The
type $F_0 A$ of \emph{words} over~$X$ is the type of lists of letters,
which lives in~$\UU$. We write concatenation of words as
juxtaposition, and identify a letter $x : X$ with the one-letter word.
The \emph{insertion of generators into words} is the map
\[
  \eta_0 : A \to F_0 A, \qquad \eta_0\,a = (0, a).
\]

\begin{lemma}
  \label{lem:eta0-any-size}
  The map $\eta_0$ is an embedding whose fibers are decidable. Hence
  its fibers are $\WW$-small for every universe~$\WW$.
\end{lemma}

\begin{proof}
  The map $\eta_0$ is the composite of $a \mapsto (0, a)$ and the
  inclusion of letters into words, both of which are embeddings with
  decidable fibers. A decidable proposition is equivalent to the
  empty type or the unit type of any universe.
\end{proof}

The \emph{one-step reduction} relation on words deletes a letter
and its adjacent formal inverse:
\[
  s \rhd t \;:\equiv\; \Sigma_{u, v : F_0 A}\, \Sigma_{x : X}\,
  (s = u\,x\,\bar x\,v) \times (t = u\,v).
\]
It takes values in~$\UU$. If $s \rhd t$ then $x\,s \rhd x\,t$.

\begin{lemma}
  \label{lem:church-rosser-words}
  For all words $u_0, v_0, u_1, v_1$ and letters $x_0, x_1$, if
  \[
    u_0\,x_0\,\bar x_0\,v_0 = u_1\,x_1\,\bar x_1\,v_1,
  \]
  then either $u_0\,v_0 = u_1\,v_1$, or there is a word $t$ with
  $u_0\,v_0 \rhd t$ and $u_1\,v_1 \rhd t$.
\end{lemma}

\begin{proof}
  By induction on $u_0$ and~$u_1$.
  \begin{enumerate}
  \item If $u_0$ and $u_1$ are empty, then $v_0 = v_1$.
  \item If $u_0$ is empty and $u_1$ is a letter $y$, then $x_0 = y$,
    $\bar x_0 = x_1$ and $v_0 = \bar x_1\,v_1$. Hence
    $\bar x_1 = x_0 = y$, and so $v_0 = y\,v_1 = u_1\,v_1$.
  \item If $u_0$ is empty and $u_1 = y\,z\,u$ with letters $y, z$, then
    $x_0 = y$, $\bar x_0 = z$ and $v_0 = u\,x_1\,\bar x_1\,v_1$. Hence
    $v_0 \rhd u\,v_1$, and $y\,z\,u\,v_1 = y\,\bar y\,u\,v_1 \rhd u\,v_1$,
    and we take $t = u\,v_1$.
  \item The cases in which $u_1$ is empty and $u_0$ is a letter, or
    $u_0$ has at least two letters, are symmetric to the previous two.
  \item If $u_0 = y_0\,u_0'$ and $u_1 = y_1\,u_1'$ with letters $y_0,
    y_1$, then $y_0 = y_1$ and
    $u_0'\,x_0\,\bar x_0\,v_0 = u_1'\,x_1\,\bar x_1\,v_1$, and we
    apply the induction hypothesis to $u_0'$ and $u_1'$ and prefix the
    letter $y_0$ to its conclusion.
  \end{enumerate}
\end{proof}

\begin{theorem}
  \label{thm:church-rosser-words}
  The relation $\rhd$ has the following Church-Rosser property. If
  $s \rhd t_0$ and $s \rhd t_1$, then either $t_0 = t_1$, or there is
  a word $t$ with $t_0 \rhd t$ and $t_1 \rhd t$.
\end{theorem}

\begin{proof}
  Write $s = u_0\,x_0\,\bar x_0\,v_0$ with $t_0 = u_0\,v_0$, and
  $s = u_1\,x_1\,\bar x_1\,v_1$ with $t_1 = u_1\,v_1$, and apply
  \Cref{lem:church-rosser-words}.
\end{proof}

We write $s \rhd^* t$ for the reflexive transitive closure of~$\rhd$,
and $s \sim t$ for its reflexive, symmetric and transitive closure,
which is the type of pairs $(n, c)$ with $n : \N$ and $c$ a chain
$s = s_0, s_1, \dots, s_n = t$ in which each $s_i$ and $s_{i+1}$ are
related by $\rhd$ in one direction or the other. Both relations take
values in~$\UU$.

\begin{lemma}
  \label{lem:common-reduct}
  If $s \sim t$, then there is a word $u$ with $s \rhd^* u$ and
  $t \rhd^* u$.
\end{lemma}

\begin{proof}
  We first show that if $s \rhd^* t_0$ and $s \rhd t_1$, then $t_0$
  and $t_1$ have a common reduct, by induction on the number of steps
  in $s \rhd^* t_0$. For zero steps we take $t_1$, and for a first
  step $s \rhd r$ followed by $r \rhd^* t_0$, the Church-Rosser
  property of \Cref{thm:church-rosser-words} gives either $r = t_1$,
  in which case $t_0$ is a common reduct, or a word $w$ with
  $r \rhd w$ and $t_1 \rhd w$, and then the induction hypothesis
  applied to $r \rhd^* t_0$ and $r \rhd w$ gives a common reduct
  of~$t_0$ and~$w$, which is also a common reduct of $t_0$
  and~$t_1$.

  Now let $s \sim t$ be given by a chain of $n$ steps, and argue by
  induction on~$n$. For $n = 0$ we have $s = t$ and take $s$ itself.
  Otherwise let $r$ be the second word of the chain, so that $s$ and
  $r$ are related by $\rhd$ in one direction or the other, and $r$ and
  $t$ are related by a chain of $n - 1$ steps, so that $r$ and $t$
  have a common reduct~$u$ by the induction hypothesis. If
  $s \rhd r$, then $u$ is a common reduct of $s$ and~$t$. If
  $r \rhd s$, then the first paragraph applied to $r \rhd^* u$ and
  $r \rhd s$ gives a word $w$ with $u \rhd^* w$ and $s \rhd^* w$, and
  $t \rhd^* u \rhd^* w$.
\end{proof}

\begin{lemma}
  \label{lem:eta0-irreducible}
  For every $a : A$, there is no word $s$ with $\eta_0\,a \rhd s$.
  Hence, if $\eta_0\,a \sim \eta_0\,b$, then $a = b$.
\end{lemma}

\begin{proof}
  A word of the form $u\,x\,\bar x\,v$ has at least two letters. For
  the second claim, \Cref{lem:common-reduct} gives a word $u$ with
  $\eta_0\,a \rhd^* u$ and $\eta_0\,b \rhd^* u$, and so
  $\eta_0\,a = u = \eta_0\,b$ by the first claim. Hence $a = b$.
\end{proof}

Concatenation respects $\sim$ in both arguments. The \emph{formal
inverse} of a word is defined by induction as follows:
\[
  [\,]^{-1} = [\,], \qquad (x\,s)^{-1} = s^{-1}\,\bar x.
\]
It respects~$\sim$, and $s\,s^{-1} \sim [\,]$ and
$s^{-1}\,s \sim [\,]$ for every word~$s$.

We write $s \approx t$ for the propositional truncation
$\lVert s \sim t \rVert$, which is an equivalence relation with values
in~$\UU$.

\subsection{The free group}
\label{sec:the-free-group}

Assume propositional truncations, function extensionality, and
effective set quotients with universe function~$\ell$, as in
\Cref{def:general-set-quotients}. Let $F A$ be the quotient of the
type of words by~$\approx$, which lives in $\UU \sqcup \ell\,\UU$,
and let $\eta_{\approx} : F_0 A \to F A$ be the quotient map. The
operations of concatenation and formal inverse respect~$\approx$, and
so induce a multiplication and an inverse on~$F A$, with neutral
element $\eta_{\approx}\,[\,]$, such that
\[
  (\eta_{\approx}\,s)(\eta_{\approx}\,t) = \eta_{\approx}\,(s\,t),
  \qquad
  (\eta_{\approx}\,s)^{-1} = \eta_{\approx}\,(s^{-1}).
\]
The group laws follow from these equations by quotient induction,
from associativity of concatenation, from the neutrality of the empty
word, and from $s\,s^{-1} \approx [\,] \approx s^{-1}\,s$. The
insertion of generators is the composite
$\eta = \eta_{\approx} \circ \eta_0 : A \to F A$.

\begin{lemma}
  \label{lem:eta-embedding}
  If $A$ is a set, then $\eta : A \to F A$ is an embedding.
\end{lemma}

\begin{proof}
  Since $F A$ is a set, it is enough to show that $\eta$ is
  left-cancellable. If $\eta\,a = \eta\,b$, then
  $\eta_0\,a \approx \eta_0\,b$ by effectivity. Because $A$ is a set,
  $a = b$ is a proposition, and so we may assume
  $\eta_0\,a \sim \eta_0\,b$, which gives $a = b$ by
  \Cref{lem:eta0-irreducible}.
\end{proof}

\begin{lemma}
  \label{lem:free-group-universal}
  For every group $G$, in any universe, and every map $f : A \to G$,
  there is a unique homomorphism $\bar f : F A \to G$ with
  $\bar f\,(\eta\,a) = f\,a$ for every $a : A$.
\end{lemma}

\begin{proof}
  Define $h : F_0 A \to G$ by induction on words as follows:
  \[
    h\,[\,] = e, \qquad
    h\,((0, a)\,s) = (f\,a)\,(h\,s), \qquad
    h\,((1, a)\,s) = (f\,a)^{-1}\,(h\,s).
  \]
  Then $h\,(s\,t) = (h\,s)(h\,t)$ by induction on~$s$, and
  $h\,(x\,\bar x) = e$ for every letter~$x$. Hence $s \rhd t$ implies
  $h\,s = h\,t$, and so does $s \rhd^* t$. If $s \approx t$, then
  $h\,s = h\,t$, because this is a proposition, $G$ being a set, and
  \Cref{lem:common-reduct} gives a common reduct of $s$ and~$t$. The
  universal property of the quotient then gives $\bar f : F A \to G$
  with $\bar f\,(\eta_{\approx}\,s) = h\,s$ for every word~$s$. In
  particular $\bar f\,(\eta\,a) = (f\,a)\,e = f\,a$, and $\bar f$ is a
  homomorphism, by quotient induction and the multiplicativity
  of~$h$.

  For uniqueness, let $f_0$ and $f_1$ be homomorphisms with
  $f_0\,(\eta\,a) = f\,a$ and $f_1\,(\eta\,a) = f\,a$ for every
  $a : A$. We show that
  $f_0\,(\eta_{\approx}\,s) = f_1\,(\eta_{\approx}\,s)$ by induction
  on~$s$, which is enough by quotient induction. For the empty word,
  both sides are the neutral element of~$G$. For $(0, a)\,s$ and
  $(1, a)\,s$, write $\eta_{\approx}\,((0, a)\,s)$ as
  $(\eta\,a)(\eta_{\approx}\,s)$ and $\eta_{\approx}\,((1, a)\,s)$ as
  $(\eta\,a)^{-1}(\eta_{\approx}\,s)$, and use that $f_0$ and $f_1$
  preserve multiplication and inverses, agree with $f$ on generators,
  and agree on $\eta_{\approx}\,s$ by the induction hypothesis. The
  type of homomorphisms $\bar f$ with $\bar f\,(\eta\,a) = f\,a$ for
  every $a$ is therefore contractible, because two such homomorphisms
  are equal by function extensionality, being a homomorphism is a
  property, and the equations are propositions, $G$ being a set.
\end{proof}

\begin{theorem}
  \label{thm:free-groups-general-quotients}
  Assume propositional truncations, function extensionality, and
  effective set quotients with universe function~$\ell$. Every type
  $A$ in $\UU$ has a free group in $\UU \sqcup \ell\,\UU$ with
  $(\UU \sqcup \ell\,\UU)$-small generators.
\end{theorem}

\begin{proof}
  Take the group $F A$ with the map~$\eta$.
  \Cref{lem:free-group-universal,lem:eta-embedding} give the first two
  conditions of \Cref{def:free-group}, and the third holds because
  $A$ is in~$\UU$ and $F A$ is in $\UU \sqcup \ell\,\UU$, so that the
  fibers of $\eta$ live in $\UU \sqcup \ell\,\UU$.
\end{proof}

\begin{corollary}
  \label{cor:free-groups-instances}
  Let $A$ be a type in~$\UU$.
  \begin{enumerate}
  \item \label{item:free-small-quotients}
    Under function and propositional extensionality, and the
    existence of set quotients, $A$ has a free group in $\UU$ with
    $\UU$-small generators.
  \item \label{item:free-set-replacement}
    Under propositional truncations, function and propositional
    extensionality, and set replacement, which together give set
    quotients by \Cref{sec:quotients}, $A$ has a free group in $\UU$
    with $\UU$-small generators.
  \item \label{item:free-large}
    Under propositional truncations and function and propositional
    extensionality, $A$ has a free group in $\UU^+$ with
    $\UU^+$-small generators.
  \end{enumerate}
\end{corollary}

\begin{proof}
  Items~(\labelcref{item:free-small-quotients})
  and~(\labelcref{item:free-set-replacement}) take $\ell$ to be the
  identity, with set quotients assumed or constructed from set
  replacement. In~(\labelcref{item:free-small-quotients}), set
  quotients give propositional truncations and are effective. Item
  (\labelcref{item:free-large}) takes $\ell\,\VV = \VV^+$, with the
  quotients constructed from propositional truncations.
\end{proof}

\subsection{The free group on a locally small type}
\label{sec:free-group-resized}

In this subsection and the two that follow, $A$ is a locally
$\UU$-small type in~$\UU^+$. The best that
\Cref{thm:free-groups-general-quotients} gives for~$A$ is a free group
with $\UU^+$-small generators, because $A$ is in~$\UU^+$. We improve
on this theorem by showing that the generators are $\UU$-small, by
describing the fibers of the insertion of generators in terms of
chains of redexes, first assuming set quotients and then without this
assumption. In the second case we also show that $\approx$ is
equivalent to a relation with values in~$\UU$, so that the free
group, which lives in~$\UU^{++}$, has a copy in~$\UU^+$.

Fix a relation ${\equiv_0} : A \to A \to \UU$ with
\[
  \Pi_{a : A}\, (a \equiv_0 a) \qquad \text{and} \qquad
  \Pi_{a, b : A}\, (a \equiv_0 b \to a = b).
\]
Since $A$ is locally $\UU$-small, the copies in~$\UU$ of the identity
types give such a relation. Let $X = \Two \times A$ and $F_0 A$ be as
in \Cref{sec:words-and-reduction}, both in~$\UU^+$.

Define relations $\equiv_X$ on letters and $\equiv_{F_0}$ on words,
with values in~$\UU$, by $(m, a) \equiv_X (n, b) :\equiv (m = n)
\times (a \equiv_0 b)$ and by induction on words as follows:
\[
  [\,] \equiv_{F_0} [\,] :\equiv \One, \qquad
  (x\,s) \equiv_{F_0} (y\,t) :\equiv (x \equiv_X y) \times (s \equiv_{F_0} t),
\]
and $\Zero$ in the remaining two cases. Each of them is logically
equivalent to the identity type of its domain.

\begin{definition}
  \label{def:redex}
  The type of \emph{redexes} of a word, with values in~$\UU$, and the
  \emph{reduct} of a word at a redex are defined by induction as
  follows:
  \begin{align*}
    \mathrm{redex}\,[\,] &:\equiv \Zero, &
    \mathrm{redex}\,(x\,[\,]) &:\equiv \Zero, &
    \mathrm{redex}\,(x\,y\,s) &:\equiv (y \equiv_X \bar x) + \mathrm{redex}\,(y\,s),
  \end{align*}
  \[
    \mathrm{reduct}\,(x\,y\,s)\,(\mathrm{inl}\,p) = s, \qquad
    \mathrm{reduct}\,(x\,y\,s)\,(\mathrm{inr}\,r) = x\,(\mathrm{reduct}\,(y\,s)\,r).
  \]
  A \emph{chain of $n$ redexes} of $s$ is empty if $n = 0$, and for
  $n + 1$ is a redex $r$ of $s$ followed by a chain of $n$ redexes of
  $\mathrm{reduct}\,s\,r$. The type $\mathrm{chain}_n\,s$ of such
  chains lives in~$\UU$, and we write $\mathrm{reduct}\,s\,\rho$ for
  the word obtained by reducing $s$ along a chain~$\rho$.
\end{definition}

\begin{lemma}
  \label{lem:redex-chains}
  For all words $s$ and $t$ and every $n : \N$, there is a chain of
  $n$ one-step reductions from $s$ to $t$ if and only if there is a
  chain $\rho$ of $n$ redexes of $s$ with $\mathrm{reduct}\,s\,\rho = t$.
\end{lemma}

\begin{proof}
  By induction on~$n$, it suffices to prove the case $n = 1$, which
  says that $s \rhd t$ if and only if $t = \mathrm{reduct}\,s\,r$ for
  some redex $r$ of~$s$. We factor this through the relation
  $\blacktriangleright$ with values in~$\UU$ defined by induction as
  follows:
  \begin{gather*}
    [\,] \blacktriangleright t :\equiv \Zero, \qquad
    (x\,s) \blacktriangleright [\,] :\equiv (x\,s) \mathrel{\mathord{\blacktriangleright}_0} [\,],\\
    (x\,s) \blacktriangleright (y\,t) :\equiv
    \bigl((x\,s) \mathrel{\mathord{\blacktriangleright}_0} (y\,t)\bigr)
    + \bigl((x \equiv_X y) \times (s \blacktriangleright t)\bigr),
  \end{gather*}
  where $(x\,y\,s) \mathrel{\mathord{\blacktriangleright}_0} t :\equiv
  (y \equiv_X \bar x) \times (s \equiv_{F_0} t)$ and
  $\mathrel{\mathord{\blacktriangleright}_0}$ is $\Zero$ on words with
  fewer than two letters. Then $s \rhd t$ if and only if
  $s \blacktriangleright t$, by induction on the prefix $u$ in
  $s = u\,x\,\bar x\,v$ in one direction and by induction on $s$ and
  $t$ in the other, and $s \blacktriangleright t$ if and only if
  $t = \mathrm{reduct}\,s\,r$ for some redex~$r$, by induction on~$s$.
\end{proof}

\subsection{The size of the insertion of generators}
\label{sec:size-of-insertion}

The following type lives in~$\UU^+$, and collects, for a word~$s$,
the ways of reducing $s$ to a generator:
\[
  \mathrm{gen}\,s \;:\equiv\;
  \Sigma_{n : \N}\, \Sigma_{\rho : \mathrm{chain}_n\,s}\,
  \fib{\eta_0}{\mathrm{reduct}\,s\,\rho}.
\]

\begin{lemma}
  \label{lem:gen-small}
  For every word $s$, the type $\mathrm{gen}\,s$ is $\UU$-small, and
  so is its propositional truncation.
\end{lemma}

\begin{proof}
  The type $\N$ is $\UU$-small, the type of chains of $n$ redexes is
  in~$\UU$, and the fibers of $\eta_0$ are $\UU$-small by
  \Cref{lem:eta0-any-size}. Sums of $\UU$-small families over
  $\UU$-small types are $\UU$-small, and so is the propositional
  truncation of a $\UU$-small type.
\end{proof}

\begin{lemma}
  \label{lem:approx-fiber}
  Assume propositional truncations, and let $A$ be a set. For every
  word~$s$, the type $\Sigma_{a : A}\, (\eta_0\,a \approx s)$ is a
  proposition, and it is equivalent to the propositional truncation
  of $\mathrm{gen}\,s$.
\end{lemma}

\begin{proof}
  If $\eta_0\,a \approx s$ and $\eta_0\,a' \approx s$, then
  $\eta_0\,a \approx \eta_0\,a'$, and so $a = a'$ by
  \Cref{lem:eta0-irreducible}, since $a = a'$ is a proposition. This
  proves the first claim, and so it is enough to give maps in both
  directions for the second. Given $\eta_0\,a \sim s$,
  \Cref{lem:common-reduct} gives a common reduct $u$, which equals
  $\eta_0\,a$ by \Cref{lem:eta0-irreducible}, and
  \Cref{lem:redex-chains} turns $s \rhd^* \eta_0\,a$ into an element
  of $\mathrm{gen}\,s$. Conversely, an element $(n, \rho, a, p)$ of
  $\mathrm{gen}\,s$ gives $s \rhd^* \mathrm{reduct}\,s\,\rho =
  \eta_0\,a$ by \Cref{lem:redex-chains}, and hence
  $\eta_0\,a \approx s$.
\end{proof}

\begin{proposition}
  \label{prop:eta-tiny}
  Assume function and propositional extensionality, propositional
  truncations and effective set quotients with some universe
  function~$\ell$, and let $A$ be a set. Then the insertion of
  generators $\eta : A \to F A$ of \Cref{sec:the-free-group} is $\UU$-small.
\end{proposition}

\begin{proof}
  Being $\UU$-small is a property of a type when the type is a
  proposition, by function and propositional extensionality, and the
  fibers of $\eta$ are propositions by \Cref{lem:eta-embedding}. By
  quotient induction it is therefore enough to show that the fiber
  over $\eta_{\approx}\,s$ is $\UU$-small for every word~$s$. By
  effectivity,
  \[
    \fib{\eta}{\eta_{\approx}\,s}
    \;\simeq\; \Sigma_{a : A}\, (\eta_0\,a \approx s),
  \]
  and this type is $\UU$-small by
  \Cref{lem:approx-fiber,lem:gen-small}.
\end{proof}

\begin{theorem}
  Assume function and propositional extensionality and set quotients.
  Every locally $\UU$-small type in $\UU^+$ has a free group in
  $\UU^+$ with $\UU$-small generators.
\end{theorem}

\begin{proof}
  Take the free group of
  \Cref{cor:free-groups-instances}(\labelcref{item:free-small-quotients}),
  which lives in~$\UU^+$, and apply \Cref{prop:eta-tiny}.
\end{proof}

\subsection{Without set quotients}
\label{sec:without-set-quotients}

Without set quotients, the free group $F A$ on $A$ given by
\Cref{cor:free-groups-instances}(\labelcref{item:free-large}) is
in~$\UU^{++}$, since $A$ is in~$\UU^+$. We show that $F A$ has a copy
in~$\UU^+$. Define the relation
\[
  s \doteqdot t \;:\equiv\; \Sigma_{m, n : \N}\,
  \Sigma_{\rho : \mathrm{chain}_m\,s}\,
  \Sigma_{\sigma : \mathrm{chain}_n\,t}\,
  (\mathrm{reduct}\,s\,\rho \equiv_{F_0} \mathrm{reduct}\,t\,\sigma),
\]
which takes values in~$\UU$.

\begin{lemma}
  \label{lem:doteq-equivalent}
  For all words $s$ and~$t$, we have $s \sim t$ if and only if
  $s \doteqdot t$. Hence $s \approx t$ is equivalent to the
  propositional truncation of $s \doteqdot t$, which takes values
  in~$\UU$.
\end{lemma}

\begin{proof}
  By \Cref{lem:common-reduct}, $s \sim t$ holds if and only if $s$ and
  $t$ have a common reduct, and by \Cref{lem:redex-chains} this holds
  if and only if $s \doteqdot t$. The second claim follows, because
  logically equivalent propositions are equivalent.
\end{proof}

\begin{theorem}
  \label{thm:free-group-no-quotients}
  Assume propositional truncations and function and propositional
  extensionality. Every locally $\UU$-small type in $\UU^+$ has a
  free group in $\UU^+$ with $\UU$-small generators.
\end{theorem}

\begin{proof}
  Let $F A$ be the free group
  of \Cref{cor:free-groups-instances}(\labelcref{item:free-large}),
  which is the quotient of $F_0 A$ by $\approx$ constructed from
  propositional truncations, in~$\UU^{++}$. We find a group $F'$
  in~$\UU^+$ with an isomorphism $k : F' \cong F A$, and take
  $\eta' = k^{-1} \circ \eta$ as the insertion of generators.

  The quotient of $F_0 A$ by the truncation of $\doteqdot$, constructed
  in the same way, lives in~$\UU^+$, since $F_0 A$ is in $\UU^+$ and
  the relation takes values in~$\UU$. By \Cref{lem:doteq-equivalent}
  it is equivalent to~$F A$, because quotients by logically equivalent
  relations are equivalent. Transporting the group structure of $F A$
  along this equivalence gives the group $F'$ and the isomorphism~$k$.

  Composition with $k$ is an equivalence between the types of
  homomorphisms out of $F A$ and out of $F'$ that preserves the
  condition of agreeing with a given map on generators, so $\eta'$ has
  the universal property of $\eta$. When $A$ is a set, it is an
  embedding, as the composite of two embeddings, and it is
  $\UU$-small, as the composite of the $\UU$-small map $\eta$ of
  \Cref{prop:eta-tiny} and an equivalence.
\end{proof}

\subsection{The main theorem}
\label{sec:main-theorem}

We take the free group on a locally $\UU$-small set in~$\UU^+$ that
has no copy in~$\UU$, and show that no group in~$\UU$ is isomorphic
to it. As discussed in \Cref{sec:setting}, it
is not enough for this that the insertion of generators is an
embedding. We use
instead that it is $\UU$-small, together with
\Cref{lem:size-contravariance}.

\begin{theorem}
  \label{thm:large-group-from-set}
  Assume propositional truncations and function and propositional
  extensionality. Let $A$ be a locally $\UU$-small set in~$\UU^+$
  with no copy in~$\UU$. Then there is a group $F$
  in~$\UU^+$ such that no group in~$\UU$ is isomorphic to~$F$.
\end{theorem}

\begin{proof}
  Let $F$ be the free group on $A$ in~$\UU^+$ with $\UU$-small
  generators given by \Cref{thm:free-group-no-quotients}, with
  insertion of generators~$\eta$. Since $A$ is a set, $\eta$ is
  $\UU$-small. An isomorphism $G \cong F$ with $G$ in~$\UU$ gives a
  copy of $F$ in~$\UU$, and then \Cref{lem:size-contravariance} applied
  to~$\eta$ gives a copy of $A$ in~$\UU$, which does not exist.
\end{proof}

The following is the main result of the paper.

\begin{theorem}
  \label{thm:more-groups}
  Assume univalence and propositional truncations. For every
  universe~$\UU$, there is a group in~$\UU^+$ that is not isomorphic to
  any group in~$\UU$.
\end{theorem}

\begin{proof}
  Apply \Cref{thm:large-group-from-set} to the type of ordinals
  in~$\UU$, which is a locally $\UU$-small set in $\UU^+$ with no
  copy in~$\UU$ by
  \Cref{lem:ordinal-univalence,thm:ordinals-no-copy}. Univalence gives
  function and propositional extensionality.
\end{proof}

Every group $G$ in~$\UU$ has a copy in~$\UU^+$, namely the group
$\Lift{\UU^+} G$ obtained by transporting the group structure of $G$
along the equivalence $G \simeq \Lift{\UU^+} G$, and
$\Lift{\UU^+} G \cong G$.

\begin{corollary}
  Assume univalence and propositional truncations. The map
  $\Lift{\UU^+}$ from the type of groups in~$\UU$ to the type of
  groups in~$\UU^+$ is not an equivalence.
\end{corollary}

\begin{proof}
  Let $F$ be the group of \Cref{thm:more-groups}. If the map had an
  inverse $L$, then $L\,F$ would be a group in~$\UU$ with
  $L\,F \cong \Lift{\UU^+}(L\,F) = F$.
\end{proof}

\begin{remark}
  \label{rem:group-structures-em-transfer}
  We may wonder whether \Cref{thm:group-structures-em} extends to
  other sets in~$\UU^+$ with no copy in~$\UU$. The conditions of
  \Cref{lem:group-structure-em} carry over along an embedding
  $j : X \to Y$ with decidable fibers, with the elements $j\,x_0$ and
  $j\,x_1$ and the function $j \circ \iota$, because every element
  of~$Y$ either is $j\,x$ for a unique $x : X$ or is not in the image
  of~$j$. Examples of such embeddings are the inclusion of $X$ in
  $X + Z$ for any type~$Z$, the map $x \mapsto (x, z_0)$ into
  $X \times Z$ for a set $Z$ with decidable equality and an element
  $z_0$, and the inclusion of one-element lists in the type of lists
  of elements of~$X$. In particular, a group structure on the type
  $F_0\,\mathrm{Ord}_{\UU}$ of words of
  \Cref{sec:words-and-reduction} gives excluded middle, by
  \Cref{lem:eta0-any-size}. The free group $F$ on
  $\mathrm{Ord}_{\UU}$ of \Cref{thm:more-groups}, a quotient of this
  type, is also a set in~$\UU^+$ with no copy in~$\UU$, by the proof
  of \Cref{thm:large-group-from-set}, and it has a group structure, so
  the theorem extends to it only if excluded middle holds. With
  $\iota$ and $x_1$ as in the proof of \Cref{thm:group-structures-em}
  for the type of ordinals, $F$ satisfies
  condition~(\labelcref{item:detects-truth}) with $\eta\,x_1$ and
  $\eta \circ \iota$, because $\eta$ is an embedding
  by~\Cref{def:free-group}(\labelcref{item:free-group-embedding}),
  whereas condition~(\labelcref{item:stable-point}) for the neutral
  element~$e$ of~$F$ implies excluded middle, because
  $\eta\,(\iota\,P) \cdot (\eta\,x_1)^{-1} = e$ holds if and only if
  $P$ holds.
\end{remark}

\section{More groups over setoids in the next universe}
\label{sec:more-egroups}

The main theorem assumes univalence and propositional truncations. In
this section we prove a counterpart with setoids in place of sets, in
pure intensional Martin-L\"of type theory with W-types, without assuming
any axioms. We define setoids and their sizes, egroups and the free
egroup on a setoid, and we show that the free egroup on the universe,
taken as a setoid under type equivalence, is an egroup in $\UU^+$ that
is isomorphic to no egroup in~$\UU$. In this section, conditions and
statements are types that may have more than one element, in the sense
of propositions as types, and no truncation occurs.

\begin{definition}
  A \emph{setoid} is a type $X$ together with a relation
  \[
    {\approx} : X \to X \to \VV,
  \]
  for a universe $\VV$, that is reflexive, symmetric and transitive,
  where these conditions are data rather than property. A
  \emph{setoid map} between setoids $X$ and $Y$ is a function of the
  underlying types that sends related elements to related elements,
  and an \emph{isomorphism} of setoids is a pair of setoid maps in
  the two directions whose two composites are pointwise related to
  the identity. A setoid is \emph{in $\UU$} if its underlying type is
  in~$\UU$ and its relation takes values in~$\UU$, and we use the
  same notation for a setoid and its underlying type.
\end{definition}

Setoids are Bishop's sets~\cite{bishop:fca}, types together with a
notion of equality between their elements. Hofmann~\cite{hofmann:thesis}
interprets function extensionality and quotient types in intensional
type theory by means of setoids, Barthe, Capretta and
Pons~\cite{barthe:capretta:pons} survey their formalizations, Palmgren
and Wilander~\cite{palmgren:wilander} construct categories of setoids,
Altenkirch, Boulier, Kaposi and Tabareau~\cite{altenkirch:setoids}
develop a setoid type theory, and Pitts~\cite{pitts:setoids} gives a
treatment of universes, improving that of
Palmgren~\cite{palmgren:setoids-and-back}.

\begin{definition}
  A setoid is \emph{$\UU$-small} if it is isomorphic to a setoid
  in~$\UU$.
\end{definition}

\begin{definition}
  An \emph{egroup} is a setoid $G$ equipped with a binary operation,
  written as juxtaposition, that is a congruence for the relation
  of~$G$ and, up to this relation, is associative, has an element $e$
  that is neutral on both sides, and has an inverse for every
  $g : G$:
  \[
    \Pi_{g : G}\, \Sigma_{g' : G}\,
    (g' g \approx e) \times (g g' \approx e).
  \]
  A \emph{homomorphism} of egroups is a setoid map $f$ of the
  underlying setoids with $f\,(g h) \approx (f\,g)(f\,h)$ for all $g$
  and~$h$, and an \emph{isomorphism} of egroups is a pair of
  homomorphisms that form an isomorphism of the underlying setoids. An
  egroup is \emph{in $\UU$} if its underlying setoid is in~$\UU$.
\end{definition}

The name egroup follows the E-sets and E-categories of \v{C}ubri\'c,
Dybjer and Scott~\cite{cubric:dybjer:scott} and of Buisse and
Dybjer~\cite{buisse:dybjer}.

In contrast to \Cref{def:group}, the underlying type is arbitrary, the
operation is required to be a congruence, and the relation takes the
place of the identity type throughout.

Fix, for the rest of the section, a type $A$ in $\UU^+$ and an
equivalence relation ${\approx} : A \to A \to \UU$. The letters
$X = \Two \times A$, the words $F_0 A$, the involution
$x \mapsto \bar x$ and the insertion of generators
$\eta_0 : A \to F_0 A$ are those of \Cref{sec:words-and-reduction}, now
in~$\UU^+$. The relations $\approx_X$ on letters and $\approx_{F_0}$
on words, with values in~$\UU$, are defined from $\approx$ as the
relations $\equiv_X$ and $\equiv_{F_0}$ of
\Cref{sec:free-group-resized} are defined from~$\equiv_0$. The words
thus form the setoid of lists over the setoid of letters, and
concatenation respects~$\approx_{F_0}$. The truncated relation written
$\approx$ in \Cref{sec:words-and-reduction} is not used in this
section.
One-step reduction deletes two adjacent
letters when the second is related to the formal inverse of the
first:
\[
  s \rhd t \;:\equiv\; \Sigma_{u, v : F_0 A}\, \Sigma_{x, y : X}\,
  (s = u\,x\,y\,v) \times (t = u\,v) \times (y \approx_X \bar x).
\]
We write again $\rhd^*$ for its reflexive transitive closure and
$\sim$ for its reflexive, symmetric and transitive closure, and the
reduction of \Cref{sec:words-and-reduction} is the case in which $y$
is~$\bar x$.

Two irreducible reducts of a word now agree only up to the letterwise
relation.
For related elements $a \approx b$ of~$A$, the word
$(0,a)\,(1,b)\,(0,b)$ reduces to $(0,b)$, by deleting its first two
letters, and to $(0,a)$, by deleting its last two, and the words
$(0,a)$ and $(0,b)$ are related but, in general, not equal. In
particular, related elements of $A$ have convertible generators,
which is to say that $\eta_0\,a \sim \eta_0\,b$ whenever
$a \approx b$.

\begin{lemma}
  \label{lem:church-rosser-modulo}
  The relation $\rhd$ has the following Church-Rosser property up to
  the letterwise relation.
  \begin{enumerate}
  \item
    If $s \rhd t_0$ and $s \rhd t_1$, then $t_0 \approx_{F_0} t_1$,
    or there are words $z_0$ and $z_1$ with $t_0 \rhd z_0$,
    $t_1 \rhd z_1$ and $z_0 \approx_{F_0} z_1$.
  \item
    If $s \approx_{F_0} s'$ and $s \rhd t$, then there is a word $t'$
    with $s' \rhd t'$ and $t \approx_{F_0} t'$.
  \item \label{item:crm-global}
    If $s \sim t$, then there are words $z_0$ and $z_1$ with
    $s \rhd^* z_0$, $t \rhd^* z_1$ and $z_0 \approx_{F_0} z_1$.
  \end{enumerate}
  Hence, if $\eta_0\,a \sim \eta_0\,b$, then $a \approx b$.
\end{lemma}

\begin{proof}
  The first claim is proved as
  \Cref{lem:church-rosser-words,thm:church-rosser-words}, with the
  letterwise relation carried through the induction on the two
  prefixes. The second is by induction on the prefix $u$ in
  $s = u\,x\,y\,v$, splitting $s'$ into a prefix, two letters and a
  suffix related to those of~$s$. The third follows from the first
  two by the argument of \Cref{lem:common-reduct}. A strip lemma,
  proved by induction on the length of a reduction sequence, extends
  the first claim to $s \rhd t_0$ and $s \rhd^* t_1$, and induction
  on the length of the chain $s \sim t$ concludes, with the second
  claim transporting reduction sequences along the letterwise
  relation. For the last claim, if $\eta_0\,a \sim \eta_0\,b$, then
  $\eta_0\,a \approx_{F_0} \eta_0\,b$ by the third claim, because a
  one-letter word has no reduction, and so $a \approx b$.
\end{proof}

The words form an egroup with the relation~$\sim$, concatenation as
multiplication, the empty word as neutral element and the formal
inverse of \Cref{sec:words-and-reduction} as inverse. Concatenation
respects~$\sim$, and the group laws hold up to~$\sim$ as in
\Cref{sec:words-and-reduction}, the cancellations
$x\,\bar x \sim [\,]$ and $\bar x\,x \sim [\,]$ holding by the
reflexivity of~$\approx$. We
call this egroup the \emph{free egroup} on the setoid $(A, \approx)$,
with $\eta_0$ as its insertion of generators. No quotient is taken,
the relation of the egroup being convertibility itself.

\begin{lemma}
  For every egroup $G$, in any universe, and every setoid map
  $f : A \to G$, there is a homomorphism $\bar f$ from the free egroup
  to $G$ with $\bar f\,(\eta_0\,a)$ related to $f\,a$ for every $a : A$,
  and any two such homomorphisms are pointwise related.
\end{lemma}

\begin{proof}
  The map $\bar f$ is defined by induction on words as in
  \Cref{lem:free-group-universal}. It sends letterwise related words
  to related elements of~$G$, because $f$ is a setoid map, and it
  preserves multiplication by induction on the first word. In a
  redex the second letter is related to the formal inverse of the
  first, so the product of their images is related to the neutral
  element. Deleting the redex therefore gives a word with related
  image. By
  \Cref{lem:church-rosser-modulo}(\labelcref{item:crm-global}),
  convertible words have reducts that are letterwise related, and
  hence their images are related.
  Uniqueness is by induction on words, using that homomorphisms of
  egroups preserve the neutral element and inverses up to the
  relation, as in \Cref{lem:free-group-universal}.
\end{proof}

The theorems below do not use this universal property.

The redexes of a word, its reducts and the chains of redexes are
defined from $\approx_X$ as in \Cref{def:redex}, with values
in~$\UU$, and a chain of $n$ redexes of $s$ gives a chain of $n$
one-step reductions from $s$ and conversely, as in
\Cref{lem:redex-chains}. As in \Cref{sec:size-of-insertion}, the
type
\[
  \mathrm{gen}\,s \;:\equiv\;
  \Sigma_{n : \N}\, \Sigma_{\rho : \mathrm{chain}_n\,s}\,
  \fib{\eta_0}{\mathrm{reduct}\,s\,\rho}
\]
collects the ways of reducing the word $s$ to a generator.

\begin{lemma}
  \label{lem:egroup-gen-small}
  For every word $s$, the type $\mathrm{gen}\,s$ is $\UU$-small.
\end{lemma}

\begin{proof}
  As in \Cref{lem:gen-small}, the chains of redexes live in~$\UU$,
  and the insertion $\eta_0$ is an embedding with decidable fibers,
  with no assumption on~$A$, so that its fibers are $\UU$-small.
\end{proof}

\begin{theorem}
  \label{thm:small-egroup-copy}
  If an egroup in $\UU$ is isomorphic to the free egroup on
  $(A, \approx)$, then the setoid $(A, \approx)$ is $\UU$-small.
\end{theorem}

\begin{proof}
  Let $G$ be an egroup in~$\UU$, and let $u$ from $G$ to the free
  egroup and $v$ in the converse direction be the homomorphisms of
  an isomorphism, so that $u\,(v\,s) \sim s$ for every word $s$ and
  $v\,(u\,y)$ is related to $y$ in~$G$ for every $y : G$. Define
  $\kappa = v \circ \eta_0 : A \to G$. The map $\kappa$ is a setoid
  map, because related elements of $A$ have convertible generators
  and $v$ sends convertible words to related elements.

  The $\UU$-small copy of $(A, \approx)$ is the setoid of generators
  inside~$G$. Let $T$ be the type
  $\Sigma_{y : G}\, \mathrm{gen}'(u\,y)$, where $\mathrm{gen}'(u\,y)$
  is a copy in $\UU$ of $\mathrm{gen}\,(u\,y)$ given by
  \Cref{lem:egroup-gen-small}, with two elements of $T$ related when
  their first components are related in~$G$, so that $T$ is a setoid
  in~$\UU$. (We remark that this setoid is the counterpart of the sum
  $\Sigma_{y' : Y'}\, F\,(g\,y')$ in the proof of
  \Cref{lem:size-contravariance}, with $\mathrm{gen}\,(u\,y)$ in place
  of the fiber over~$y$.) The map from $A$ to $T$ sends $a$ to
  $\kappa\,a$ together with a reduction of $u\,(\kappa\,a)$ to a
  generator, which exists by
  \Cref{lem:church-rosser-modulo}(\labelcref{item:crm-global}),
  because $u\,(\kappa\,a) \sim \eta_0\,a$ and a one-letter word has
  no reduction, so that $u\,(\kappa\,a)$ reduces to a word that is
  letterwise related to~$\eta_0\,a$. Such a word is a one-letter word
  $(0, c)$ with $c \approx a$, that is, the generator~$\eta_0\,c$.
  The map from $T$ to $A$ sends $(y, w)$ to the generator that $w$
  reduces $u\,y$ to. For the composite on~$A$, the word
  $u\,(\kappa\,a)$ reduces to the chosen generator and is
  convertible to $\eta_0\,a$, so the two generators are related, by
  the last claim of \Cref{lem:church-rosser-modulo}. For the
  composite on~$T$, if $w$ reduces $u\,y$ to $\eta_0\,c$, then
  $\kappa\,c = v\,(\eta_0\,c)$ is related to $v\,(u\,y)$, and hence
  to~$y$. The map from $A$ to $T$ is a setoid map because $\kappa$
  is. The map from $T$ to $A$ is a setoid map because, if $y$ and
  $y'$ are related in~$G$ and $u\,y$ and $u\,y'$ reduce to
  $\eta_0\,c$ and $\eta_0\,c'$, then
  $\eta_0\,c \sim u\,y \sim u\,y' \sim \eta_0\,c'$, and so
  $c \approx c'$ by the last claim of
  \Cref{lem:church-rosser-modulo}. Hence $(A, \approx)$ is
  isomorphic to~$T$.
\end{proof}

\begin{proposition}
  \label{prop:universe-setoid}
  The universe $\UU$, with type equivalence as the relation, is a
  setoid whose underlying type is in $\UU^+$ and whose relation
  takes values in~$\UU$, and this setoid is not $\UU$-small.
\end{proposition}

\begin{proof}
  The type $X \simeq Y$ of equivalences of two types in $\UU$ lives
  in~$\UU$. For the second claim, an isomorphism of this setoid with
  a setoid $T$ in~$\UU$ gives maps $S : \UU \to T$ and
  $R : T \to \UU$ together with an equivalence $R\,(S\,X) \simeq X$
  for every $X : \UU$, the relation being equivalence, which is
  impossible by \Cref{lem:universe-not-retract}.
\end{proof}

\begin{theorem}
  \label{thm:more-egroups}
  There is an egroup in $\UU^+$ that is isomorphic to no egroup
  in~$\UU$, namely the free egroup on the universe setoid.
\end{theorem}

\begin{proof}
  The underlying type of the free egroup on the universe setoid is
  the type of words over~$\Two \times \UU$, which is in~$\UU^+$, and
  its relation $\sim$ takes values in~$\UU^+$, as $\rhd$ does,
  because the sums in the definition of $\rhd$ range over words, so
  this egroup is in~$\UU^+$. An egroup in $\UU$ isomorphic to it would
  make the universe setoid $\UU$-small, by
  \Cref{thm:small-egroup-copy}, which is impossible by
  \Cref{prop:universe-setoid}.
\end{proof}

In contrast to \Cref{thm:more-groups}, no axiom is assumed, the type of
generators is the universe itself rather than the type of ordinals, and
the argument of \Cref{sec:more-types} replaces the Burali-Forti argument
of \Cref{sec:more-sets}. The relation of the universe setoid takes
values in $\UU$ with no univalence, whereas the local $\UU$-smallness of
the universe is given by univalence, and this is the key difference of
the setoid formulation. A group is a set with group structure, an egroup
is a setoid with a compatible group structure, and neither
\Cref{thm:more-groups} nor the present theorem subsumes the other. The
two developments follow the same plan, with words, their reductions, and
the type of reductions of a word to a generator, which gives the size of
the fibers of the insertion of generators. In the development for
setoids, every construction carries the relations and is shown to
respect them.

\section{More algebraic structures in the next universe}
\label{sec:free-structures}

The construction of \Cref{sec:more-groups} is specific to groups.
Besides the universal property, it gives that the insertion of
generators is an embedding and that it is $\UU$-small. We describe
another route to these two properties, which applies to the free
structures of other algebraic theories, such as abelian groups and
commutative rings, and we derive from it that there are also more
abelian groups and more commutative rings in the next universe. We then
generalize this to other algebraic theories
in~\Cref{thm:more-structures}. We assume univalence and propositional
truncations, as for the main theorem. From category theory we use
filtered categories and their colimits, and the preservation of colimits
by left adjoints~\cite{maclane:categories}.

Fix an algebraic theory, that is, a collection of operation symbols
with finite arities together with a collection of equations between
terms. For a set $E$, we write $F E$ for the free structure on~$E$
and $\eta_E : E \to F E$ for the insertion of generators.

\subsection{The filtered colimit presentation}

We write $[n]$ for the type with $n$ elements, whose equality is
decidable. For the algebraic theories we have in mind, the elements
of $F[n]$ have normal forms, and their equality is decidable. In the
free abelian group on $[n]$, a normal form is a formal sum
$k_0 X_0 + \dots + k_{n-1} X_{n-1}$ with integer coefficients, and in
the free commutative ring on $[n]$ it is a formal polynomial with
integer coefficients in the variables $X_0, \dots, X_{n-1}$.

Every set $E$ is the filtered colimit of the finite sets $[n]$ over the
functions $f : [n] \to E$, and the free structure on $E$ is
correspondingly the filtered colimit of the free structures $F[n]$.
Consider the category $I_E$ whose objects are the pairs $(n, f)$ with
$n : \N$ and $f : [n] \to E$, and whose arrows from $(n, f)$ to $(m, g)$
are the functions $p : [n] \to [m]$ with $f = g \circ p$. We think of
$f$ as a substitution of elements of $E$ for the variables
$X_0, \dots, X_{n-1}$.

The category $I_E$ is filtered. It has the object $(0, f)$ with $f$
the empty function, and two objects $(n, f)$ and $(m, g)$ have arrows,
given by the two inclusions, to the object $(n + m, h)$, where $h$ is
$f$ on the first $n$ elements of $[n + m]$ and $g$ on the last~$m$.
To coequalize parallel arrows $p$ and $q$ from $(n,f)$ to $(m,g)$,
form the undirected graph on $[m]$ with an edge joining $p\,i$ to
$q\,i$ for each $i$ in~$[n]$. We can enumerate its connected
components by their least vertices, since the graph is finite and
its edges are given by a finite list. The map $g$ is constant on
each component, since $g\,(p\,i) = f\,i = g\,(q\,i)$ for every~$i$
in~$[n]$. Hence the map sending each vertex to its component gives an
arrow over $E$ that coequalizes $p$ and~$q$.

An arrow $p$ from $(n, f)$ to $(m, g)$ induces a homomorphism
$F p : F[n] \to F[m]$, which substitutes the variable $X_{p\,i}$
for~$X_i$. This gives a functor from $I_E$ to the category of
structures, which sends $(n, f)$ to~$F[n]$, and
\[
  F E = \mathrm{colim}_{(n, f)}\, F[n],
\]
where the colimit is taken in the category of sets. The free structure
functor is left adjoint to the forgetful functor, so this holds for
the colimit in the category of structures, and this colimit is
computed in sets because $I_E$ is filtered and the operations are
finitary. For each operation, we take representatives of its finitely
many arguments at a common stage and apply the operation there.
Filteredness makes the resulting class independent of the stage and
of the representatives, and each $F[n]$ satisfies the equations of the
theory, so the colimit in sets carries the structure of the colimit in
structures. Hence $F E$ is a quotient of the sum
$\Sigma_{(n, f) : I_E}\, F[n]$ by the equivalence relation generated by
the arrows of the colimiting diagram. Since $I_E$ is filtered, two
elements $((n, f), u)$ and $((m, g), v)$ of this sum, with $u : F[n]$
and $v : F[m]$, are related precisely when they agree at a common
stage:
\begin{align*}
  ((n, f), u) \approx ((m, g), v) \;:\equiv\;
  & \exists_{(k, h) : I_E}\,
    \exists_{p : (n, f) \to (k, h)}\, \\
  & \exists_{q : (m, g) \to (k, h)}\,
    (F p\; u = F q\; v).
\end{align*}
The insertion of generators sends $x : E$ to the class of the variable
$X_0$ of $F[1]$ at the pair $(1, \lambda \_ .\, x)$. We write $u\,f$
for the image in $F E$ of an element $u$ of $F[n]$ at the pair
$(n, f)$. An arrow $p$ of~$I_E$, on the left, gives a
commuting triangle of the colimiting cocone, on the right, because
$(F p\; u)\,g = u\,f$ for every $u : F[n]$:
\[
  \begin{tikzcd}[column sep=small]
    {[n]} \arrow[rr, "p"] \arrow[dr, "f"'] & & {[m]} \arrow[dl, "g"] \\
    & E &
  \end{tikzcd}
  \qquad\qquad
  \begin{tikzcd}[column sep=small]
    F[n] \arrow[rr, "F p"] \arrow[dr, "u \,\mapsto\, u\,f"'] & &
    F[m] \arrow[dl, "v \,\mapsto\, v\,g"] \\
    & F E &
  \end{tikzcd}
\]

For two elements at the same stage $(n, f)$, we can moreover
coequalize the two arrows to the common stage, so that the two
elements agree along a single arrow out of $(n, f)$. This gives the following \emph{substitution condition},
which holds for every theory.

\begin{quote}
  For every $(n, f) : I_E$ and all $u$ and $v$ in $F[n]$ with
  $u\,f = v\,f$ in $F E$, there are, in an unspecified way, an object
  $(m, g)$ of~$I_E$ and an arrow $p : (n, f) \to (m, g)$ with
  $F p\; u = F p\; v$ in $F[m]$.
\end{quote}

The converse also holds, since $F p\; u = F p\; v$ gives
$u\,f = (F p\; u)\,g = (F p\; v)\,g = v\,f$. The arrow $p$ is a
substitution of variables for variables that unifies $u$ and $v$ and
through which $f$ factors. For abelian groups and commutative rings,
we may take $p$ to be a surjection, because we can enumerate the
image of any $p : [n] \to [m]$, and the inclusion of these variables
preserves and reflects equality of normal forms.

\subsection{The fibers of the insertion of generators}
\label{sec:fibers-of-generators}

We illustrate how the substitution condition determines the fibers of
the insertion of generators, taking the free abelian group $A(E)$ and
the free commutative ring $R(E)$ as examples, and writing
$e_0, e_1, e_2$ for generators in~$E$. The condition gives $(m, g)$
and $p$ in an unspecified way, and this is enough, because we use them
only to prove propositions.

In $A(E)$, the equation $2 e_0 - e_1 = e_2$ amounts to $e_0 = e_1$
and $e_1 = e_2$. The only formal substitution of variables for
variables that identifies the normal forms $2 X_0 - X_1$ and $X_2$
sends all three variables to a single variable $X$, since the two
normal forms then become $X$, and it is compatible with the given
substitution precisely when $e_0 = e_1 = e_2$. Similarly, in $R(E)$
the equation $e_0^2 e_1 = e_0^3$ amounts to $e_0 = e_1$, and the
equation $e_0 e_1 = e_2^3$ holds for no $e_0$, $e_1$ and~$e_2$.

The insertion of generators is left-cancellable in both theories.
If $\eta_E\,e_0 = \eta_E\,e_1$, the substitution condition gives,
in an unspecified way, a substitution that identifies $X_0$ and
$X_1$ and through which the substitution $f : [2] \to E$ with
$f\,0 = e_0$ and $f\,1 = e_1$ factors. The two variables must be sent
to the same variable, so $e_0 = e_1$. This equality is a proposition
because $E$ is a set. Hence $\eta_E$ is an embedding, since $F E$ is a
set.

In $A(E)$, the fiber of $\eta_E$ over $e_0 - e_1 + e_2$ is
$(e_0 = e_1) \vee (e_1 = e_2)$. The two disjuncts give the points
$e_2$ and $e_0$ of the fiber, which are equal when both disjuncts
hold. The fiber over $e_0 - e_1 + 2 e_2$ is empty. In $R(E)$,
the fiber over $e_0^2 - e_0 e_1 + e_2$ is $e_0 = e_1$. We show how to
obtain such a finite disjunction for the fiber over $u\,f$ in either
theory, for $u$ in $F[n]$ and $f : [n] \to E$.

To compare $u\,f$ with $\eta_E\,e$, extend $f$ to $f' : [n+1] \to E$
by sending $n$ to~$e$. Then $u\,f = \eta_E\,e$ precisely when
$u\,f' = X_n\,f'$, where we regard $u$ as an element of $F[n+1]$.
Consider the surjections $p : [n+1] \to [m]$ for which
substituting $X_{p\,i}$ for each $X_i$ in $u$ gives $X_{p\,n}$. There
are finitely many surjections to consider, since $m \leq n+1$, and we
can test the equality by normal forms. For each such $p$, a search
through $[n]$ must find an $i$ with $p\,i = p\,n$. Otherwise we could
evaluate the variables in $\mathbb{Z}$, setting $X_{p\,n}$ first to $0$
and then to $1$ and all other variables to $0$ both times. The value of the
substituted term would be the same in both evaluations, since $u$
uses only the first $n$ variables.

By the substitution condition, a point of the fiber gives, in an
unspecified way, such a $p$ for which $f\,i = f\,j$ whenever $i,j<n$
and $p\,i = p\,j$. Conversely, given such a $p$ and these equations,
define $g : [m] \to E$ by taking $g\,k = f\,i$ for the least $i<n$
with $p\,i = k$. Such an index exists for every $k$ by surjectivity
and the preceding paragraph. The equations give $g\,(p\,j) = f\,j$
for every $j<n$, so evaluating at $g$ gives $u\,f = \eta_E\,e$
with $e = g\,(p\,n)$. The fiber is a proposition, so it is
equivalent to the disjunction over these surjections of the
conjunctions of the indicated equations.

If $E$ is locally $\UU$-small, each of these equations has a copy
in~$\UU$, and so does the finite disjunction of finite conjunctions,
since $\UU$-small types are closed under finite sums and products
and under propositional truncation. By quotient induction this gives
$\UU$-small fibers over all elements of $F E$, since being
$\UU$-small is a property.

\subsection{More abelian groups and commutative rings}
\label{sec:more-abelian-groups}

We now account for the size of the quotient, as in
\Cref{sec:without-set-quotients}, for abelian groups and commutative
rings. Let $E$ be a locally $\UU$-small set in~$\UU^+$. The sum
$\Sigma_{(n, f) : I_E}\, F[n]$ lives in~$\UU^+$, and the
equivalence relation generated by the arrows of the colimiting
diagram takes values in~$\UU^+$, so that the quotient constructed from
propositional truncations lives in~$\UU^{++}$.

By filteredness, an element $u$ at the pair $(n, f)$ and an element
$v$ at the pair $(m, g)$ are related if and only if there are, in an
unspecified way, arrows $p$ from $(n, f)$ and $q$ from $(m, g)$ to a
common pair $(k, h)$ with $F p\; u = F q\; v$ in $F[k]$. As in the
substitution condition, we may take $p$ and $q$ to be jointly
surjective. There are finitely many such pairs of functions, and for
each of them a function $h$ that makes them arrows exists if and only
if $f$ and $g$ take equal values at indices with the same image
in~$[k]$, which is a finite conjunction of identity types of~$E$.
These identity types have copies in~$\UU$, and equality in $F[k]$ is
decidable. Hence the relation is equivalent to a relation with values
in~$\UU$, and the quotient of the sum by this relation is a copy of
$F E$ in~$\UU^+$. The structure of $F E$ and its insertion of
generators transport to this copy as in the proof of
\Cref{thm:free-group-no-quotients}, and the insertion of generators
remains a $\UU$-small embedding.

The argument of \Cref{thm:large-group-from-set} now applies to
abelian groups and commutative rings. Suppose that the set $E$
moreover has no copy in~$\UU$, as is the case for the type of
ordinals in~$\UU$. Then the underlying set of the copy of $A(E)$
in~$\UU^+$ has no copy in~$\UU$, by \Cref{lem:size-contravariance}
applied to its insertion of generators. Hence this abelian group
in~$\UU^+$ is isomorphic to no group in~$\UU$, which gives another
proof of \Cref{thm:more-groups}. In the same way, the copy of $R(E)$
in~$\UU^+$ is a commutative ring that is isomorphic to no ring
in~$\UU$.

\subsection{Other algebraic theories}
\label{sec:other-theories}

Besides the substitution condition, which holds for every theory, the
above arguments use three properties of abelian groups and commutative
rings. We now discuss them for an arbitrary theory.

The first property is that the inclusion of variables reflects equality,
so that we may take $p$ to be a surjection. This holds for every theory.
Suppose that $F i\; u = F i\; v$ for an injection $i : [k] \to [m]$ and
elements $u$ and $v$ of~$F[k]$. The homomorphism $F[m] \to F[k]$ that
sends $X_{i\,j}$ to $X_j$ and the remaining variables to $u$ is a
retraction of~$F i$, and hence $u = v$.

The second property is that terms can be evaluated in $\mathbb{Z}$,
which we used to distinguish variables. It is enough that the theory has
a structure with two distinct elements, which take the place of $0$
and~$1$.

The third property is that equality in $F[n]$ is decidable. It is enough
that $F[n]$ is locally $\UU$-small. This is the case if the operation
symbols and the equations of the theory are indexed by types in~$\UU$,
because two terms are equal in $F[n]$ precisely when there is, in an
unspecified way, a derivation of their equality from the equations. The
quotient of the type of terms by this relation, constructed from
propositional truncations, lives in~$\UU^+$. Hence $F[n]$ lives
in~$\UU^+$, and so does the sum $\Sigma_{(n, f) : I_E}\, F[n]$, as
in~\Cref{sec:more-abelian-groups}. The fiber over $u\,f$ is then the
disjunction over all surjections $p : [n+1] \to [m]$, where the
conjunction for $p$ includes the equation $F p\; u = X_{p\,n}$
in~$F[m]$, and the equation $F p\; u = F q\; v$ is included in the same
way in the relation that defines the copy of $F E$ in~$\UU^+$.

This gives the following.

\begin{theorem}
  \label{thm:more-structures}
  Assume univalence and propositional truncations. Consider an algebraic
  theory whose operation symbols and equations are indexed by types
  in~$\UU$ and that has a structure with two distinct elements. Then
  there is a structure of this theory in~$\UU^+$ that is isomorphic to no
  structure in~$\UU$.
\end{theorem}

\begin{proof}
  Let $E$ be the type of ordinals in~$\UU$, which is a locally
  $\UU$-small set in~$\UU^+$ with no copy in~$\UU$. By the above
  discussion, the arguments
  of~\Cref{sec:fibers-of-generators,sec:more-abelian-groups} apply to
  this theory, and so $F E$ has a copy in~$\UU^+$ whose insertion of
  generators is $\UU$-small. If this copy were isomorphic to a
  structure in~$\UU$, then $E$ would have a copy in~$\UU$
  by~\Cref{lem:size-contravariance}.
\end{proof}

The theorem applies, for example, to lattices. It also applies to the
theory given by a set $S$ in $\UU$ of unary operation symbols, without
equations. In this case, an element of $F[n]$ is a finite sequence of
elements of $S$ applied to a variable, so that $F[0]$ is empty and, for
$n \geq 1$, equality in $F[n]$ is decidable precisely when equality in
$S$ is.

\section{Discussion}
\label{sec:discussion}

The results of the paper have the following assumptions.
\begin{enumerate}
\item \Cref{sec:more-types} is in pure intensional Martin-L\"of type
  theory and assumes no axioms, except for the side remark on the
  uniqueness of universe embeddings, which assumes univalence.
\item \Cref{sec:more-sets,sec:more-magmas-and-monoids,sec:group-structure-on-ordinals}
  assume univalence only, with two exceptions in~\Cref{sec:more-sets}.
  \Cref{prop:powerset-resizing} also assumes propositional truncations
  and propositional resizing, and the example of the set truncation of the
  universe also assumes that images of $\UU$-small types in locally
  $\UU$-small types are $\UU$-small.
\item \Cref{sec:more-groups} constructs free groups using function and
  propositional extensionality, without univalence. Set quotients are
  assumed in some of the results, and constructed from propositional
  truncations in others. The main theorem, \Cref{thm:more-groups},
  assumes univalence and propositional truncations.
\item \Cref{sec:more-egroups}, which proves the counterpart of the main
  theorem for setoids, \Cref{thm:more-egroups}, is in pure intensional
  Martin-L\"of type theory and assumes no axioms.
\item \Cref{sec:free-structures} has the same assumptions as the main
  theorem, namely univalence and propositional truncations.
\end{enumerate}
For Sections~\ref{sec:more-types} to~\ref{sec:more-egroups}, we know
exactly which assumptions each result uses, because the formalization
deliberately takes them as explicit hypotheses of the results, rather
than as postulates, and so Agda checks that the stated assumptions
suffice.

We discuss how stronger assumptions simplify the proof of the main
theorem, and consider other constructions of a group and other
structures. We then prove the main theorem without univalence. We close
with three questions about sets in the next universe. The questions are
formalized, each as the type that it asks to be inhabited.

\subsection{Stronger assumptions}

The axiom of choice is equivalent to the assertion that every inhabited
set admits a group structure, by a classical theorem of Hajnal and
Kert\'esz~\cite{hajnal:kertesz}. Their theorem is proved in set theory.
We take the axiom of choice in the form of~\cite[Section~3.8]{hottbook},
which says that a product of inhabited sets indexed by a set is
inhabited. It implies excluded middle~\cite[Section~10.1.5]{hottbook}
and the well-ordering theorem~\cite[Section~10.4]{hottbook}, and the
classical proof carries over to sets in a universe. The type of ordinals
is pointed by the empty ordinal, so choice gives, in an unspecified way,
a group in $\UU^+$ whose underlying set is the type of ordinals. This
group has no copy in~$\UU$ by~\Cref{thm:ordinals-no-copy}. Some use of
excluded middle is necessary here, because any group structure on the
type of ordinals gives excluded middle for~$\UU$
by~\Cref{thm:group-structures-em}.

Under excluded middle every set has decidable equality, so we can
construct the free group on the type of ordinals as the set of
reduced words, which lives in~$\UU^+$. A reduced word is in the
image of the insertion of generators precisely when it consists of a
single positive letter. We can decide this by inspection of the word,
and the letter then determines the generator. Hence the
fibers of the insertion are decidable propositions and have copies
in~$\UU$.

Excluded middle also gives propositional resizing. Resizing alone
suffices for two steps in the construction of~\Cref{sec:more-groups}.
For words $s$ and $t$ over a set in~$\UU^+$, the relation
$s \approx t$ is a proposition in~$\UU^+$ and hence has a copy
in~$\UU$. Taking these copies gives an equivalent relation with
values in~$\UU$.
The quotient constructed from propositional truncations as
in~\Cref{sec:quotients} then lives in~$\UU^+$. The insertion of
generators is an embedding, so its fibers are propositions in
$\UU^+$ and have copies in~$\UU$ as well.
By~\Cref{rem:resizing-locally-small}, resizing also makes every set
in~$\UU^+$ locally $\UU$-small, so that~\Cref{thm:large-group-from-set}
applies to every set in~$\UU^+$ with no copy in~$\UU$.

\subsection{Other constructions of a group}

In~\Cref{sec:more-magmas-and-monoids} we used ordinal addition to
equip the type of ordinals with a monoid structure. The insertion of
a commutative cancellative monoid into its Grothendieck group is
injective, but ordinal addition is not commutative.

Let $E$ be a set. We say that a type is \emph{Bishop-finite} if it is
equivalent, in an unspecified way, to the type with $n$ elements for
some $n : \N$. The complemented Bishop-finite subsets of~$E$ form a
group under symmetric difference. Taking characteristic functions
identifies this group with the group of functions from $E$ to the
two-element group whose support is Bishop-finite, under pointwise
multiplication. To send each element of $E$ to its singleton in this
group would require every singleton to be complemented, which is
equivalent to decidable equality on~$E$.

For example, take $E$ to be the set truncation of~$\UU$. Every function
from $\UU$ to the booleans factors uniquely through~$E$, because the
booleans form a set. There is such a function taking both values if and
only if De Morgan's law holds, which is excluded middle for negated
propositions. Given $f : \UU \to \Two$ with $f\,X = 0$ and $f\,Y = 1$,
and a proposition $P$ in~$\UU$, the type
$(P \to X) \times (\neg P \to Y)$ is equivalent to $X$ if $P$ holds and
to $Y$ if $\neg P$ holds, and so, by univalence, the value of $f$ at
this type decides~$\neg P$. Conversely, De Morgan's law gives the
function that decides whether a type is empty. See
also~\cite{escardo:streicher:2016}. Suppose that no such function takes
both values. Then every function from $E$ to the booleans is constant,
and evaluation at the image of the empty type gives an equivalence $(E
\to \Two) \simeq \Two$. If $E$ were Bishop-finite, it would have
decidable equality, and the function that decides whether an element of
$E$ is the image of the empty type would take both values. Hence $E$ is
not Bishop-finite. The constant function at the non-neutral element has
support all of~$E$, so only the neutral function has Bishop-finite
support, and the group is trivial.

The free abelian group on the type of ordinals gives another proof
of~\Cref{thm:more-groups}, as we saw in~\Cref{sec:more-abelian-groups}.

\subsection{Other structures}

For pointed types, magmas and monoids, there are more such structures
in the next universe by~\Cref{ex:more-structures}, because the type
of ordinals carries them. The same argument applies to posets and to
categories, because every set is a poset under equality and a
category with identity arrows only. For posets there is a related
phenomenon in domain theory, where the directed complete posets that
arise predicatively live in the next universe~\cite{deJongEscardo2021},
and a nontrivial directed complete poset with a copy in the universe
below exists exactly when the type of propositions $P$ in~$\UU$ with
$\neg\neg P \to P$ has a copy in~$\UU$, which amounts to a resizing
principle~\cite{deJongEscardo2023}.

For abelian groups and commutative rings we used free structures, and
the same argument applies to other algebraic theories, such as that of
lattices, as we saw in~\Cref{sec:other-theories}. The question whether
there are more structures of a given kind in the next universe also
arises for structures that are not given by an algebraic theory, such as
fields.

\subsection{The main theorem without univalence}
\label{sec:without-univalence}

In the proof of~\Cref{thm:more-groups}, we use univalence to show that
the type of ordinals is a locally $\UU$-small set with no copy
in~$\UU$. Assuming function and propositional extensionality instead,
we can take the quotient of this type by equivalence of ordinals.
Although we assume univalence in~\Cref{sec:more-sets}, the proofs
of~\Cref{lem:at-most-one-simulation,lem:transfer-structure} use at most
function extensionality, and so we can apply these lemmas here.

\begin{proposition}
  \label{prop:quotient-of-ordinals}
  Assume function and propositional extensionality and propositional
  truncations. The quotient of $\mathrm{Ord}_{\UU}$ by the relation
  $\simeq_o$ is a locally $\UU$-small set in~$\UU^+$ with no copy
  in~$\UU$.
\end{proposition}

\begin{proof}
  By~\Cref{lem:at-most-one-simulation}, the relation $\simeq_o$ is
  proposition-valued, and it takes values in~$\UU$. By
  \Cref{sec:quotients}, the quotient $Q$ constructed from propositional
  truncations is a set in~$\UU^+$ and is effective. We write $[\alpha]$
  for the class of an ordinal~$\alpha$. By effectivity, the type
  $[\alpha] = [\beta]$ is equivalent to $\alpha \simeq_o \beta$, and
  hence is $\UU$-small. Since being $\UU$-small is a property of a
  proposition, it follows by quotient induction that $Q$ is locally
  $\UU$-small.

  The proofs of \Cref{lem:iterated-lower-set,lem:lower-set-lc}, with
  equivalence of ordinals in place of equality, show without univalence
  that
  \[
    (\alpha \mathbin{\downarrow} a) \mathbin{\downarrow} (b, l)
    \;\simeq_o\; \alpha \mathbin{\downarrow} b
  \]
  for $l : b < a$, and that $a = b$ if $\alpha \mathbin{\downarrow} a
  \simeq_o \alpha \mathbin{\downarrow} b$. We write
  $\alpha \lhd_o \beta$ for the type
  $\Sigma_{b : \beta}\, (\alpha \simeq_o \beta \mathbin{\downarrow} b)$,
  which lives in~$\UU$ and is a proposition, because $b$ is unique. An
  equivalence of ordinals restricts to equivalences of their lower sets,
  and so the relation $\lhd_o$ is invariant under equivalence and
  induces a relation $<$ on $Q$ with values in~$\UU$. For elements $a$
  and $b$ of an ordinal~$\alpha$, we have $b < a$ if and only if
  $\alpha \mathbin{\downarrow} b \lhd_o \alpha \mathbin{\downarrow} a$,
  and the elements of $Q$ below $[\alpha \mathbin{\downarrow} a]$ are
  those of the form $[\alpha \mathbin{\downarrow} b]$ for a unique
  $b < a$.

  We show that $<$ is a well-order. It is transitive, because a lower
  set of a lower set of an ordinal is equivalent to a lower set of the
  ordinal. It is well founded, because $[\alpha \mathbin{\downarrow} a]$
  is accessible for every $a : \alpha$, by induction on the
  accessibility of~$a$, and hence so is~$[\alpha]$. To show that it is
  extensional, suppose that $[\alpha]$ and $[\beta]$ have the same
  predecessors. Then for every $a : \alpha$ there is a unique
  $b : \beta$ with $\alpha \mathbin{\downarrow} a \simeq_o \beta
  \mathbin{\downarrow} b$, and for every $b : \beta$ there is a unique
  such $a : \alpha$. This gives an equivalence of the underlying types,
  which preserves and reflects the order, and so
  $\alpha \simeq_o \beta$, which says that $[\alpha] = [\beta]$.

  Suppose that $Q$ has a copy in~$\UU$. By~\Cref{lem:transfer-structure},
  the order of $Q$ makes this copy into an ordinal $\sigma$ in~$\UU$,
  with an equivalence $q : \sigma \to Q$ that preserves and reflects the
  order. Let $f : \sigma \to \sigma$ be the function with
  $q\,(f\,s) = [\sigma \mathbin{\downarrow} s]$. Then $f$ is a
  simulation, because the elements of $Q$ below
  $[\sigma \mathbin{\downarrow} t]$ are those of the form
  $[\sigma \mathbin{\downarrow} s]$ for a unique $s < t$. Hence $f$ is
  the identity function, by~\Cref{lem:at-most-one-simulation}. For the
  element $t$ of $\sigma$ with $q\,t = [\sigma]$, this gives
  $q\,t = q\,(f\,t) = [\sigma \mathbin{\downarrow} t] < [\sigma] = q\,t$,
  which is impossible, because a well-founded relation is irreflexive.
\end{proof}

\begin{theorem}
  \label{thm:more-groups-without-univalence}
  Assume propositional truncations and function and propositional
  extensionality. For every universe~$\UU$, there is a group in~$\UU^+$
  that is not isomorphic to any group in~$\UU$.
\end{theorem}

\begin{proof}
  Apply \Cref{thm:large-group-from-set} to the set
  of~\Cref{prop:quotient-of-ordinals}.
\end{proof}

The same applies to other algebraic structures. \Cref{sec:free-structures}
uses univalence only to obtain function and propositional extensionality
and the properties of the type of ordinals. If we take $E$ to be the set
of~\Cref{prop:quotient-of-ordinals} in the proof
of~\Cref{thm:more-structures}, we conclude that this theorem also holds
under the assumptions of~\Cref{thm:more-groups-without-univalence}.

\subsection{Questions about sets in the next universe}

The examples of~\Cref{sec:more-sets} all use univalence, and that
of~\Cref{prop:quotient-of-ordinals} uses function and propositional
extensionality and propositional truncations. In~\Cref{sec:more-egroups}
we obtained a setoid in~$\UU^+$ with no isomorphic copy in~$\UU$,
without axioms.

\begin{question}
  In Martin-L\"of type theory with W-types and no axioms, is there a set
  in $\UU^+$ with no copy in~$\UU$?
\end{question}

Under the uniqueness of identity proofs~\cite{StreicherT:invitt}, the
universe $\UU$ is such a set, by~\Cref{cor:universe-no-copy}. We expect
that it is also consistent with this type theory that there is no such
set.

For the free group construction by reduced words it suffices that
the set of generators has decidable equality. Under excluded middle
the type of ordinals has decidable equality and has no copy in~$\UU$.
We ask the following under the assumptions of~\Cref{thm:more-groups}.

\begin{question}
  Is there a set in $\UU^+$ with decidable equality and no copy
  in~$\UU$?
\end{question}

We expect that it is consistent that there is no such set.

The $\UU$-smallness of the type $\Omega_{\UU}$ of propositions
in~$\UU$ is a resizing axiom~\cite{deJongEscardo2023}, and we
assume neither it nor its negation. This axiom asks for a copy of
the whole type $\Omega_{\UU}$ in~$\UU$. The propositional resizing
of~\Cref{rem:resizing-locally-small} asks for a copy in~$\UU$ of
each proposition in~$\UU^+$. The predicates on the universe with
values in $\Omega_{\UU}$ also form a set in~$\UU^+$.

\begin{question}
  \label{q:powerset}
  Is there a copy in~$\UU$ of the type of functions from $\UU$
  to~$\Omega_{\UU}$?
\end{question}

Excluded middle is consistent with our assumptions and gives
propositional resizing, and so it is consistent that there is no such
copy, by~\Cref{prop:powerset-resizing}. We do not know whether
propositional resizing can be removed from the assumptions of this
proposition.

\end{document}